\documentclass[12pt]{article}

\usepackage[T1]{fontenc}
\usepackage{lmodern}
\usepackage{amsmath}
\usepackage{amsthm}
\usepackage{amsfonts}
\usepackage{mathrsfs}
\usepackage{setspace}
\usepackage{fullpage}
\usepackage{amssymb}
\usepackage{breqn}
\usepackage{enumitem}
\usepackage{authblk}
\usepackage{comment}
\usepackage{hyperref}
\usepackage{pgf,tikz}
\usepackage{graphicx}
\usepackage{subcaption}
\usepackage{booktabs}
\usepackage{microtype}
\usepackage{xcolor}

\hypersetup{
  colorlinks=true,
  linkcolor=blue!45!black,
  citecolor=blue!45!black,
  urlcolor=blue!45!black,
  pdftitle={Extremal Gain of Graph Copies under Random Completion},
  pdfauthor={Xiamiao Zhao, Yuanpei Wang, Junpeng Zhou}
}

\newtheorem{thm}{Theorem}[section]
\newtheorem{lem}[thm]{Lemma}

\newtheorem{prop}[thm]{Proposition}
\newtheorem{conjecture}[thm]{Conjecture}
\newtheorem{problem}[thm]{Problem}

\newtheorem{cor}[thm]{Corollary}
\newtheorem{rem}[thm]{Remark}

\DeclareMathOperator{\Aut}{Aut}
\newcommand{\ex}{\operatorname{ex}}
\newcommand{\CG}{\mathcal{M}}
\newcommand{\E}{\mathbb{E}}
\newcommand{\PP}{\mathbb{P}}
\newcommand{\ind}{\mathbf 1}

\newcommand{\cQ}{\mathcal Q}

\numberwithin{equation}{section}

\begin{document}

\title{Extremal Gain of Graph Copies under Random Completion}

\author{Xiamiao Zhao\thanks{Department of Mathematical Sciences, Tsinghua University, Beijing 100084, China. Email: \texttt{zxm23@mails.tsinghua.edu.cn}}\quad
Yuanpei Wang\thanks{Department of Mathematics, Shanghai University, Shanghai 200444, P.R. China. Email: \texttt{boyuan@shu.edu.cn}}\quad
Junpeng Zhou\thanks{Corresponding author. Department of Mathematics, Shanghai University, Shanghai 200444, P.R. China. Email: \texttt{junpengzhou@shu.edu.cn}.}}

\date{}
\maketitle

\begin{abstract}
Fix $p\in(0,1)$. Let $G^p$ be obtained from a graph $G$ by adding every non-edge independently with probability $p$. For a fixed graph $F$, we choose $G$ to maximise the expected gain
$\E\bigl[N(F,G^p)-N(F,G)\bigr]$,
that is, the expected number of new copies of $F$ created by the operation. We first prove an endpoint principle for every sequence $p=p(n)$. If $\lim_{n\to\infty}p(n)=0$, then extremal graphs asymptotically maximise potential copies of $F$ that are missing exactly one required edge. If $\lim_{n\to\infty}p(n)=1$, then extremal graphs can be made $F$-free by deleting $o(n^2)$ edges and have $\ex(n,F)+o(n^2)$ edges. Thus random completion interpolates between a semi-induced extremal problem and the Tur\'an problem for $F$.

We then consider a fixed probability $p\in(0,1)$. The general problem is a graphon variational problem. If $F$ dominates each of its non-empty subgraphs in homomorphism density, we determine its value exactly. The optimum depends only on $e(F)$ and is attained by a constant graphon of an explicit density. This gives complete structural results for standard bipartite graphs. For $K_{s,t}$ with $s,t\ge2$ and for every even cycle, every asymptotically extremal graph sequence is quasirandom. For stars and for paths of even length, the extremal graphons are exactly the regular graphons of the optimal density.

For cliques the extremal structure is different. We prove that, for every $r\ge3$, every $n\ge r$, and every $p\in(0,1)$, each extremal graph for $K_r$ is a balanced complete multipartite graph $T_s(n)$ for some $s$, where the choice of $s$ depends on $r$, $p$, and $n$. We prove that $s$ is bounded in terms of $r$ alone and determine the asymptotic $K_4$ phase diagram $T_5\to T_4\to T_3$ among balanced multipartite templates. This connects the inducibility problem for a four-clique with one edge deleted to the Tur\'an problem for $K_4$, with $T_4$ as an intermediate optimiser.
\end{abstract}



\section{Introduction}

All graphs in this paper are finite and simple. Let $F$ be a fixed graph with at least one edge. For a graph $G$, let $N(F,G)$ be the number of unlabelled, not necessarily induced, copies of $F$ in $G$. Given $p\in(0,1)$, form $G^p$ from $G$ by retaining every edge of $G$ and adding each non-edge independently with probability $p$. Set
\[
  \Phi_{F,p}(G):=\E\bigl[N(F,G^p)-N(F,G)\bigr]
\]
and
\[
  \CG_{F,p}(n):=\max_{|V(G)|=n}\Phi_{F,p}(G).
\]
Thus $\Phi_{F,p}(G)$ is the expected number of copies of $F$ that are created by the operation, and $\CG_{F,p}(n)$ is the largest such expected gain over all $n$-vertex host graphs. We call a graph attaining this maximum extremal. In this paper we study the value of $\CG_{F,p}(n)$ and, whenever possible, the structure of the extremal graphs.

A principal motivation comes from inducibility, which asks for the largest possible density of a prescribed induced subgraph. For graphs $H$ and $G$, let $N_{\mathrm{ind}}(H,G)$ be the number of vertex subsets $U\subseteq V(G)$ such that $G[U]$ is isomorphic to $H$. The \emph{inducibility} of $H$ is
\[
  i(H):=\lim_{n\to\infty}
  \max_{|V(G)|=n}\frac{N_{\mathrm{ind}}(H,G)}{\binom{n}{v(H)}}.
\]
For $h=v(F)$, let $\mathcal H_h$ contain one representative of each isomorphism class of graphs on $h$ vertices. For $H\in\mathcal H_h$ and $0\le j\le e(F)$, define
\[
 c_j(F,H):=\frac{1}{|\Aut(F)|}
 \left|\left\{\varphi:V(F)\overset{\mathrm{bij}}{\longrightarrow}V(H):
 |\varphi(E(F))\setminus E(H)|=j\right\}\right|,
\]
where $\varphi(E(F))=\{\varphi(u)\varphi(v):uv\in E(F)\}$. A potential copy with $j\ge1$ missing edges is created with probability $p^j$. Summing over the induced graphs on $h$-vertex sets gives
\begin{equation}\label{eq:induced-gain}
 \Phi_{F,p}(G)=\sum_{H\in\mathcal H_h}
 \left(\sum_{j=1}^{e(F)}c_j(F,H)p^j\right)N_{\mathrm{ind}}(H,G).
\end{equation}
Identity~\eqref{eq:induced-gain} expresses random completion as a weighted inducibility problem for every $F$.

For $F=K_r$, we have $c_j(K_r,H)=1$ if $j=\binom r2-e(H)$ and $c_j(K_r,H)=0$ otherwise. Hence
\begin{equation}\label{eq:induced-clique-gain}
 \Phi_{K_r,p}(G)=\sum_{\substack{H\in\mathcal H_r\\H\ne K_r}}
 p^{\binom r2-e(H)}N_{\mathrm{ind}}(H,G).
\end{equation}
Let $K_r^-$ be obtained from $K_r$ by deleting one edge. Uniformly over all $n$-vertex graphs $G$,
\[
 \Phi_{K_r,p}(G)=pN_{\mathrm{ind}}(K_r^-,G)
 +O_r\!\left(p^2\binom nr\right).
\]
The small-probability limit therefore singles out the inducibility of $K_r^-$, whereas a fixed positive probability retains contributions from all incomplete induced patterns.

The problem is also related to classical non-induced extremal questions. Supersaturation asks how many copies of $F$ must occur after the edge count passes the $F$-free threshold \cite{ErdosSimonovitsSupersaturation}. At the most local level, if one adds exactly one chosen non-edge, completing all other edges gives the host $K_n$ with that edge deleted and maximises the number of copies created by the addition. Random completion is different because all non-edges are tested simultaneously and independently. The host must balance the number of potential copies against the number of missing edges required to complete each one. Consequently, an $F$-free extremal graph need not maximise the gain. Indeed, our fixed-probability results produce quasirandom or regular extremal sequences for several bipartite graphs, while cliques lead to complete multipartite graphs whose number of parts depends on $p$.

Adding random edges to a deterministic host is classical in the theory of randomly perturbed graphs \cite{BohmanEtAl,KrivelevichEtAl}. Those works ask when the random edges force a monotone property. Here the host itself is chosen so that the expected increase in a prescribed subgraph count is as large as possible. The induced-count formulation \eqref{eq:induced-clique-gain} also connects the clique problem to edge-statistics: Alon, Hefetz, Krivelevich, and Tyomkyn \cite{AlonEtAl} study how many vertex subsets of a fixed order induce a prescribed number of edges.

If $F$ has isolated vertices and $n\ge v(F)$, deleting them does not change the extremal graphs on $n$ vertices. Indeed, if $F^\circ$ is obtained from $F$ by deleting its $a$ isolated vertices, then every copy of $F^\circ$ in an $n$-vertex graph extends to exactly $\binom{n-v(F^\circ)}a$ copies of $F$. We therefore assume throughout that $F$ has no isolated vertices.

The cases $p=0$ and $p=1$ are immediate. At $p=0$ the gain is zero for every graph, while at $p=1$ every potential copy is completed and every $F$-free graph attains the maximum $N(F,K_n)$. The limiting regimes $\lim_{n\to\infty}p(n)=0$ and $\lim_{n\to\infty}p(n)=1$ are more informative. If $p$ tends to zero, a potential copy of $F$ missing one required edge contributes $p$, while one missing at least two required edges contributes $O(p^2)$. If $p$ tends to one, almost every potential copy is completed, and the first-order losses come from copies already present in $G$ and from non-edges of $G$. Between these endpoints, when $p\in(0,1)$ is fixed, all missing-edge patterns contribute at the same asymptotic scale.

The first result describes the two limits. For an injection $\varphi:V(F)\hookrightarrow V(G)$, set $d_G(\varphi):=|\varphi(E(F))\setminus E(G)|$. Define
\[
 D_F(G):=\frac{|\{\varphi:V(F)\hookrightarrow V(G):d_G(\varphi)=1\}|}{|\Aut(F)|},
 \qquad D_F(n):=\max_{|V(G)|=n}D_F(G),
\]
and $\eta_F:=\lim_{n\to\infty}D_F(n)/N(F,K_n)$. Thus $D_F(G)$ counts potential copies with exactly one missing required edge; pairs outside $E(F)$ are unrestricted. Lemma~\ref{lem:averaging} proves that the limit exists. Let $\ex(n,F)$ be the maximum number of edges in an $n$-vertex $F$-free graph, and define its \emph{Tur\'an density} (see \cite{ErdosSimonovits}) by
\[
  \pi(F):=\lim_{n\to\infty}\frac{\ex(n,F)}{\binom n2}.
\]
For $s\ge1$, let $T_s(n)$ be the complete $s$-partite graph on $n$ vertices whose part sizes differ by at most one.

\begin{thm}\label{thm:endpoint}
For every sufficiently large $n$, let $p_n\in(0,1)$ and let $G_n$ maximise $\Phi_{F,p_n}$ among all $n$-vertex graphs.
\begin{enumerate}[label=\textup{(\roman*)}]
\item If $\lim_{n\to\infty}p_n=0$, then
\[
  \lim_{n\to\infty}\frac{D_F(G_n)}{N(F,K_n)}=\eta_F
\]
and
$\frac{\CG_{F,p_n}(n)}{N(F,K_n)} =\eta_Fp_n+o(p_n)$.
\item If $\lim_{n\to\infty}p_n=1$ and $q_n:=1-p_n$, then
$N(F,G_n)=o\bigl(q_nN(F,K_n)\bigr)$,
$G_n$ differs from an $F$-free graph in $o(n^2)$ edges, and
$e(G_n)=\ex(n,F)+o(n^2)$.
Moreover,
$\frac{\CG_{F,p_n}(n)}{N(F,K_n)} =1-e(F)\bigl(1-\pi(F)\bigr)q_n+o(q_n)$.
If $\chi(F)=k+1\ge3$, then $G_n$ differs from $T_k(n)$ in $o(n^2)$ edges.
\end{enumerate}
\end{thm}

Part~\textup{(i)} identifies the first-order problem near zero: only placements with one missing required edge matter. Part~\textup{(ii)} gives a structural description near one at the dense scale: the extremal graphs are within $o(n^2)$ edge edits of an $F$-free graph and have $\ex(n,F)+o(n^2)$ edges. Thus the theorem makes the interpolation between one-edge completion and the Tur\'an problem quantitative.

No relation between $p_n$ and $n$ is required. In particular, $p_n=1/\log n$ is governed by the one-edge-defect problem, while $p_n=1-1/\log n$ is governed by the Tur\'an problem. For general $F$, the small-$p$ endpoint is closely related to semi-inducibility, introduced by Basit, Granet, Horsley, K\"undgen, and Staden \cite{BasitEtAl}. In that problem one prescribes which edges and non-edges must appear on a vertex set and maximises the resulting density. Here the prescribed non-edge is the unique required edge of $F$ that remains absent before completion. The large-$p$ endpoint uses the graph removal lemma and the Erd\H{o}s--Simonovits stability theorem.

For cliques, the identities $D_{K_r}(G)=N_{\mathrm{ind}}(K_r^-,G)$ and $\eta_{K_r}=i(K_r^-)$ identify the small-$p$ endpoint with an ordinary inducibility problem. Liu, Mubayi, and Reiher \cite[Theorem~1.13]{LiuMubayiReiher} determined $i(K_r^-)$ for every $r\ge4$, with the optimum attained asymptotically by a balanced complete multipartite graph whose number of parts is explicit. Their theorem therefore gives the exact first-order coefficient in Theorem~\ref{thm:endpoint}\textup{(i)} for cliques. More recently, Liu, Ma, and Zhu \cite{LiuMaZhu} determined the inducibility of every non-complete Tur\'an graph with at least two parts, proved uniqueness of the extremal Tur\'an host for all sufficiently large orders, and established a corresponding stability theorem. Since $K_r^-=T_{r-1}(r)$, their results also apply to the induced problem at our small-probability endpoint. These results describe the value and structure of that endpoint, but knowing the optimum for individual induced patterns does not determine the optimum of their weighted sum in \eqref{eq:induced-clique-gain}.

If $F$ is bipartite, then $\pi(F)=0$. Hence the value near one has the simpler expansion
\[
  \frac{\CG_{F,1-q}(n)}{N(F,K_n)}=1-e(F)q+o(q)
\]
in the joint limit $n\to\infty$ and $q=q_n\to0$ described by Theorem~\ref{thm:endpoint}. At the dense $n^{v(F)}$ scale, the subquadratic value of $\ex(n,F)$ is invisible. In particular, the error $o(n^2)$ does not identify the leading term of the extremal edge count on the subquadratic Tur\'an scale. A sharper description near one for a particular bipartite graph requires stability at the natural subquadratic scale of its Tur\'an problem.

We next fix $p\in(0,1)$. A graphon is a symmetric measurable function $W:[0,1]^2\to[0,1]$. Graphons and bounded measurable kernels are identified up to equality almost everywhere. A graphon is called $\rho$-regular if $\int_0^1W(x,y)\,dy=\rho$ for almost every $x$. For a graph $H$, let
\begin{equation}\label{eq:hom-density}
  t(H,W):=\int_{[0,1]^{V(H)}}\prod_{uv\in E(H)}W(x_u,x_v)\,d\mathbf x
\end{equation}
be its homomorphism density. Set
\begin{equation}\label{eq:completion-graphon}
  W_p:=p+(1-p)W
\end{equation}
and
\begin{equation}\label{eq:psi-def}
  \Psi_{F,p}(W):=t(F,W_p)-t(F,W).
\end{equation}
Here $W_p$ is the graphon obtained by retaining the edges represented by $W$ and filling the remaining edge mass with probability $p$. Accordingly, $\Psi_{F,p}(W)$ is the limiting normalised gain in $F$-copies.
The normalised extremal value is
\begin{equation}\label{eq:gamma-def}
  \gamma_F(p):=\lim_{n\to\infty}
  \frac{\CG_{F,p}(n)}{N(F,K_n)}.
\end{equation}
We prove in Lemma~\ref{lem:graphon-variational} that this limit exists and
$\gamma_F(p)=\max_W\Psi_{F,p}(W)$.
Thus fixed completion probability gives a genuine graphon variational problem.

A graph $F$ with $e(F)\ge2$ is called \emph{dominating} if
$t(H,W)^{1/e(H)}\le t(F,W)^{1/e(F)}$
for every graphon $W$ and every subgraph $H\subseteq F$ with at least one edge. Conlon and Lee \cite{ConlonLee} studied this class systematically. For a graph $H$ with at least one edge, define $\|W\|_H:=t(H,|W|)^{1/e(H)}$ on the vector space of bounded symmetric real measurable kernels modulo equality almost everywhere. The graph $H$ is called \emph{weakly norming} if $\|\cdot\|_H$ is a norm. Every weakly norming graph is dominating, and every path of even length is dominating \cite{ConlonLee,Hatami}.

For $m\ge2$ and $p\in(0,1)$, define
\begin{equation}\label{eq:rho-def}
  \rho_m(p):=
  \frac{p(1-p)^{1/(m-1)}}
  {1-(1-p)^{m/(m-1)}}
\end{equation}
and
\begin{equation}\label{eq:Lambda-def}
  \Lambda_m(p):=
  \frac{p^m}
  {\bigl(1-(1-p)^{m/(m-1)}\bigr)^{m-1}}.
\end{equation}

If $e(F)=1$, then $F=K_2$ under our assumption that $F$ has no isolated vertices. In this case
\[
  \Phi_{K_2,p}(G)=p\left(\binom n2-e(G)\right),
\]
so the empty graph is the unique finite extremal graph. We therefore restrict the next theorem to graphs with at least two edges.

\begin{thm}\label{thm:dominating}
\emergencystretch=2em
Let $F$ be a dominating graph with $m\ge2$ edges, and let $p\in(0,1)$. Then
\[
  \gamma_F(p)=\Lambda_m(p).
\]
The constant graphon $W\equiv\rho_m(p)$ attains the variational maximum $\max_W\Psi_{F,p}(W)$ of Lemma~\ref{lem:graphon-variational}. Every extremal graphon $W$ satisfies
\[
  t(K_2,W)=\rho_m(p)
  \quad\text{and}\quad
  t(F,W)=\rho_m(p)^m.
\]
\end{thm}

The theorem evaluates the variational problem completely for every dominating graph. Its value depends only on $m=e(F)$, not on the shape of $F$, and its equality statement turns known forcing results into structural descriptions. A graph $F$ is called \emph{forcing} if the equalities
\[
  t(K_2,W)=\rho
  \quad\text{and}\quad
  t(F,W)=\rho^{e(F)}
\]
with $0<\rho<1$ imply that $W\equiv\rho$ almost everywhere.

We state the resulting structure in the language of finite graphs. For subsets $X,Y\subseteq V(G)$, let $e_G(X,Y)$ be the number of ordered pairs $(x,y)\in X\times Y$ with $xy\in E(G)$. A graph sequence $(G_n)$ with $|V(G_n)|=n$ is called \emph{quasirandom of density $\rho$} if
\[
  \max_{X,Y\subseteq V(G_n)}
  \bigl|e_{G_n}(X,Y)-\rho|X||Y|\bigr|=o(n^2).
\]
It is called \emph{asymptotically $\rho$-regular} if
\[
  \lim_{n\to\infty}\frac1n\sum_{v\in V(G_n)}
  \left|\frac{d_{G_n}(v)}n-\rho\right|=0.
\]
Finally, $(G_n)$ is asymptotically extremal for $F$ at probability $p$ if
\[
  \lim_{n\to\infty}\frac{\Phi_{F,p}(G_n)}{N(F,K_n)}
  =\gamma_F(p).
\]
The next theorem gives these concrete structural properties for several classical bipartite graphs.

\begin{thm}\label{thm:bipartite}
Fix $p\in(0,1)$.
\begin{enumerate}[label=\textup{(\roman*)}]
\item Let $s,t\ge2$. A graph sequence is asymptotically extremal for $K_{s,t}$ if and only if it is quasirandom of density $\rho_{st}(p)$.
\item Let $\ell\ge2$. A graph sequence is asymptotically extremal for $C_{2\ell}$ if and only if it is quasirandom of density $\rho_{2\ell}(p)$.
\item Let $t\ge2$. A graph sequence is asymptotically extremal for $K_{1,t}$ if and only if it is asymptotically $\rho_t(p)$-regular.
\item Let $\ell\ge1$. A graph sequence is asymptotically extremal for the path $P_{2\ell+1}$ if and only if it is asymptotically $\rho_{2\ell}(p)$-regular.
\end{enumerate}
In every case the normalised extremal value is $\Lambda_{e(F)}(p)$.
\end{thm}

Here $P_k$ denotes the path on $k$ vertices. Complete bipartite graphs and even cycles are weakly norming, while $K_{s,t}$ with $s,t\ge2$ and every even cycle are forcing \cite{CGW,Hatami,SkokanThoma}. The path $P_{2\ell+1}$ has even length and is dominating \cite{ConlonLee}. Our method does not cover paths of odd length. The first case not settled here is $P_4$.

We next consider the most classical non-bipartite graphs, the cliques. Their fixed-$p$ structure is different: instead of quasirandom graphs, complete multipartite graphs occur. The next theorem reduces the optimisation over all graphs to the choice of the number of parts.

\begin{thm}\label{thm:exact-turan}
Let $r\ge3$, $n\ge r$, and $p\in(0,1)$. Every $n$-vertex graph maximising $\Phi_{K_r,p}$ is isomorphic to $T_s(n)$ for some integer
$r-1\le s\le \min\{n-1,S_r\}$,
where $S_r$ depends only on $r$. Consequently,
\[
  \CG_{K_r,p}(n)=
  \max_{r-1\le s\le n-1}\Phi_{K_r,p}(T_s(n)).
\]
\end{thm}

For the four-clique calculation, we use the following notation. Place $r$ labelled balls independently and uniformly into $s$ boxes. If $A_i$ is the number of balls in box $i$, set
$M_{r,s}:=\sum_{i=1}^s\binom{A_i}{2}$
and
$\psi_{r,s}(p):=\E\bigl[p^{M_{r,s}}\ind_{\{M_{r,s}\ge1\}}\bigr]$.

For $K_3$, the optimal template is always $T_2(n)$; see Lemma~\ref{lem:three-balancing}. Thus $K_4$ is the smallest clique for which the optimal number of parts can change with $p$. For this first non-trivial case we obtain a complete phase diagram.

\begin{thm}\label{thm:K4}
Let $\alpha_4$ be the unique root in $(0,1)$ of
\[
  61p^5+476p^2+357p-108=0,
\]
and let $\beta_4$ be the unique root in $(0,1)$ of
\[
  37p^5+188p^2+141p-204=0.
\]
The optimal balanced multipartite templates are specified by
\[
 \arg\max_{s\ge1}\psi_{4,s}(p)=
 \begin{cases}
  \{5\},&0<p<\alpha_4,\\
  \{4,5\},&p=\alpha_4,\\
  \{4\},&\alpha_4<p<\beta_4,\\
  \{3,4\},&p=\beta_4,\\
  \{3\},&\beta_4<p<1.
 \end{cases}
\]
Here the template with $s$ parts is the sequence $(T_s(n))_{n\ge s}$, and ties at transition probabilities refer to the limiting normalised gain $\psi_{4,s}(p)$. For each fixed $p\notin\{\alpha_4,\beta_4\}$, there is an integer $N(p)$ such that, for all $n\ge N(p)$, the unique extremal graph is the corresponding $T_s(n)$, up to isomorphism. Numerically,
\[
  \alpha_4\approx0.231,
  \qquad
  \beta_4\approx0.715.
\]
\end{thm}

The three phases connect two different classical extremisers. At small $p$, the template $T_5(n)$ comes from the inducibility of $K_4^-$: the value $i(K_4^-)=72/125$ is attained asymptotically by $T_5(n)$, as first proved by Hirst \cite{Hirst}. At the other end, Theorem~\ref{thm:endpoint}\textup{(ii)} selects $T_3(n)$, the maximum-edge $K_4$-free graph, when $\lim_{n\to\infty}p(n)=1$. At $p=1$ itself every $K_4$-free graph has the same gain, so it is the first-order loss near one, rather than the endpoint value alone, that selects the Tur\'an extremiser. The intermediate template $T_4(n)$ is optimal on a non-empty interval even though it neither maximises the induced $K_4^-$-density nor is $K_4$-free. Its advantage comes from the weighted contribution of configurations missing two or more edges. Thus the transition $T_5\to T_4\to T_3$ describes how a weighted inducibility problem moves from the induced extremal construction to the Tur\'an construction, with an intermediate phase that neither endpoint alone predicts.

The paper is organised as follows. Section~\ref{sec:missing} gives the missing-edge polynomial and the graphon formulation. Section~\ref{sec:endpoints} proves Theorem~\ref{thm:endpoint}. Section~\ref{sec:fixed} proves Theorems~\ref{thm:dominating} and~\ref{thm:bipartite}. Section~\ref{sec:cliques} proves the clique reduction and the bound on the number of parts. Appendix~\ref{app:K4} contains the calculation for Theorem~\ref{thm:K4}.

\section{The missing-edge polynomial and graphon formulation}\label{sec:missing}

For non-negative integers $a,b$, write $(a)_b:=\prod_{j=0}^{b-1}(a-j)$, with $(a)_0:=1$. In particular, $(a)_b=0$ whenever $b>a$. Let $G$ be an $n$-vertex graph. Two injective maps $\varphi,\varphi':V(F)\to V(G)$ are equivalent if $\varphi'=\varphi\circ\sigma$ for some $\sigma\in\Aut(F)$. A \emph{potential copy} of $F$ in $G$ is an equivalence class of injective maps. For such a class $\varphi$, set
\[
  d_G(\varphi):=
  \bigl|\{uv\in E(F):\varphi(u)\varphi(v)\notin E(G)\}\bigr|.
\]
Thus $d_G(\varphi)$ is the number of required edges of $F$ missing from the placement, and it does not depend on the representative. For $0\le j\le e(F)$, let $A_j(F,G)$ be the number of potential copies $\varphi$ with $d_G(\varphi)=j$. Then
\[
  A_0(F,G)=N(F,G),
  \qquad
  \sum_{j=0}^{e(F)}A_j(F,G)=N(F,K_n)=\frac{(n)_{v(F)}}{|\Aut(F)|}.
\]
In particular, $D_F(G)=A_1(F,G)$ is the number of placements in which exactly one required edge is absent.

\begin{prop}\label{prop:polynomial}
For every graph $G$ and every $p\in(0,1)$,
\[
  \Phi_{F,p}(G)=\sum_{j=1}^{e(F)}A_j(F,G)p^j.
\]
\end{prop}

\begin{proof}
Fix a potential copy $\varphi$. If $d_G(\varphi)=0$, then the copy is already present in $G$ and contributes zero to the gain. If $d_G(\varphi)=j\ge1$, then precisely those $j$ missing required edges must be added. These are distinct non-edges because $\varphi$ is injective and $F$ is simple. They are added independently, so the probability is $p^j$. Summing over all potential copies proves the formula.
\end{proof}

\begin{lem}\label{lem:averaging}
For every fixed $p\in(0,1)$, the sequence $\CG_{F,p}(n)/N(F,K_n)$, $n\ge v(F)$, is non-increasing. The sequence $D_F(n)/N(F,K_n)$, $n\ge v(F)$, is also non-increasing. In particular, both sequences have limits.
\end{lem}

\begin{proof}
Let $k$ be an integer with $n\ge k\ge v(F)$, let $G$ be an $n$-vertex graph, and choose a $k$-set $U\subseteq V(G)$ uniformly at random. Thus $k$ is the order of the induced subgraph sampled from $G$. Every potential copy of $F$ in $G$ is contained in $U$ with probability $\binom{n-v(F)}{k-v(F)}/\binom nk=\binom{k}{v(F)}/\binom{n}{v(F)}$.
Proposition~\ref{prop:polynomial} and linearity of expectation give
\[
  \E\Phi_{F,p}(G[U])
  =\frac{\binom{k}{v(F)}}{\binom{n}{v(F)}}\Phi_{F,p}(G).
\]
Thus some $k$-set $U$ satisfies
\[
  \frac{\Phi_{F,p}(G[U])}{\binom{k}{v(F)}}
  \ge
  \frac{\Phi_{F,p}(G)}{\binom{n}{v(F)}}.
\]
Since $N(F,K_t)=v(F)!\binom{t}{v(F)}/|\Aut(F)|$, maximising over $G$ proves the first assertion. The same argument applies to $D_F(G)$ because every potential copy counted by $D_F(G)$ is contained in $U$ with the same probability.
\end{proof}

For a graph $G$ on $[n]$, its standard step graphon $W_G$ is obtained by partitioning $[0,1]$ into equal intervals $I_1,\ldots,I_n$ and setting $W_G(x,y)=1$ on $I_i\times I_j$ exactly when $ij\in E(G)$. For a bounded measurable kernel $U$, define its cut norm by
\[
  \|U\|_{\square}:=\sup_{S,T\subseteq[0,1]}
  \left|\int_{S\times T}U(x,y)\,dx\,dy\right|,
\]
where the supremum is over measurable sets. For graphons $U,W$, put
\[
  \delta_{\square}(U,W):=\inf_{\varphi}\|U-W^\varphi\|_{\square},
  \qquad W^\varphi(x,y):=W(\varphi(x),\varphi(y)),
\]
where $\varphi$ ranges over measure-preserving bijections of $[0,1]$, understood modulo null sets. Compactness statements below refer to the metric quotient that identifies graphons at cut distance zero, also called weakly isomorphic graphons.

The next lemma records the graphon limit of the problem. Recall $\gamma_F$ from \eqref{eq:gamma-def} and $\Psi_{F,p}$ from \eqref{eq:psi-def}.

\begin{lem}\label{lem:graphon-variational}
For every fixed $p\in(0,1)$,
$\gamma_F(p) =\max_W\Psi_{F,p}(W)$.
The maximum is attained.
\end{lem}

\begin{proof}
Let $G$ be an $n$-vertex graph. The number of injective homomorphisms from $F$ to $G$ is $|\Aut(F)|N(F,G)$. The number of all homomorphisms that are not injective is at most $C_Fn^{v(F)-1}$, where $C_F$ depends only on $F$. Since $N(F,K_n)=\Theta_F(n^{v(F)})$, the non-injective maps contribute a relative error $O_F(n^{-1})$. Hence, uniformly over all $G$,
\begin{equation}\label{eq:copy-graphon-comparison}
  \frac{N(F,G)}{N(F,K_n)}=t(F,W_G)+O_F(n^{-1}).
\end{equation}
For an injective map $\varphi:V(F)\to V(G)$, the probability that every required edge of $F$ is present in $G^p$ is
\[
  \prod_{uv\in E(F)}
  \bigl(p+(1-p)\ind_{\{\varphi(u)\varphi(v)\in E(G)\}}\bigr).
\]
Indeed, a required edge already in $G$ contributes the factor $1$, while a required non-edge contributes the factor $p$. Averaging this product over injective maps, subtracting the copies already present in $G$, and using the same injective-versus-homomorphism comparison as in \eqref{eq:copy-graphon-comparison} gives
\begin{equation}\label{eq:gain-graphon-comparison}
  \frac{\Phi_{F,p}(G)}{N(F,K_n)}
  =\Psi_{F,p}(W_G)+O_F(n^{-1}),
\end{equation}
uniformly over $G$.

The quotient graphon space is compact in cut distance \cite[Theorem~5.1]{LovaszSzegedyAnalyst}, and every homomorphism density is continuous in this metric \cite{LovaszSzegedy}. Thus $\Psi_{F,p}$ attains a maximum. Every graphon is the cut limit of a sequence of finite graphs, so applying \eqref{eq:gain-graphon-comparison} to an approximating sequence shows that $\gamma_F(p)$ is at least this maximum. Conversely, take graphs maximising $\Phi_{F,p}$ and pass to a cut-convergent subsequence. Continuity and \eqref{eq:gain-graphon-comparison} give the reverse inequality. Lemma~\ref{lem:averaging} gives existence of the finite normalised limit. This proves the identity and completes the proof of the lemma.
\end{proof}

\begin{prop}\label{prop:log-convex}
For every fixed $F$ and every $n\ge v(F)$, the function
$x\longmapsto\log\CG_{F,e^x}(n)$, $x<0$,
is convex. The function $x\mapsto\log\gamma_F(e^x)$ is also convex.
\end{prop}

\begin{proof}
For each graph $G$, Proposition~\ref{prop:polynomial} gives
\[
  \Phi_{F,e^x}(G)=\sum_{j=1}^{e(F)}A_j(F,G)e^{jx}.
\]
Graphs for which this expression is zero do not affect the extremal maximum. For every other graph, set
\[
  w_j(x):=\frac{A_j(F,G)e^{jx}}
  {\sum_{i=1}^{e(F)}A_i(F,G)e^{ix}}
  \quad\text{and}\quad
  \overline j(x):=\sum_jjw_j(x).
\]
Then
\[
  \frac{d^2}{dx^2}\log\Phi_{F,e^x}(G)
  =\sum_jw_j(x)\bigl(j-\overline j(x)\bigr)^2\ge0.
\]
Thus $x\mapsto\log\Phi_{F,e^x}(G)$ is convex. Since $\log\CG_{F,e^x}(n)=\max_{|V(G)|=n}\log\Phi_{F,e^x}(G)$, the finite extremal function is a maximum of convex functions and is therefore convex. Subtracting the constant $\log N(F,K_n)$ preserves convexity. The second assertion now follows by taking the pointwise limit of the normalised finite functions. The limit is finite because $0<\gamma_F(p)\le1$ for $p\in(0,1)$.
\end{proof}

\section{The two endpoint regimes}\label{sec:endpoints}

\subsection{The endpoint near zero}

\begin{lem}\label{lem:small-p}
For every $n\ge v(F)$ and $p\in(0,1)$,
\begin{equation}\label{eq:small-p-bounds}
  pD_F(n)
  \le \CG_{F,p}(n)
  \le pD_F(n)+p^2N(F,K_n).
\end{equation}
If $G$ maximises $\Phi_{F,p}$, then
\begin{equation}\label{eq:small-p-defect}
  D_F(G)\ge D_F(n)-pN(F,K_n).
\end{equation}
\end{lem}

\begin{proof}
Choose a graph $H$ with $D_F(H)=D_F(n)$. Proposition~\ref{prop:polynomial} gives
$\Phi_{F,p}(H)\ge pD_F(n)$,
which proves the lower bound in \eqref{eq:small-p-bounds}.

For every graph $G$, the terms with $j\ge2$ satisfy $p^j\le p^2$. Hence
\[
\begin{aligned}
  \Phi_{F,p}(G)
  &\le pD_F(G)+p^2\sum_{j=2}^{e(F)}A_j(F,G)\\
  &\le pD_F(n)+p^2N(F,K_n).
\end{aligned}
\]
This proves the upper bound in \eqref{eq:small-p-bounds}. If $G$ is extremal, then
\[
  pD_F(n)
  \le\Phi_{F,p}(G)
  \le pD_F(G)+p^2N(F,K_n).
\]
Dividing by $p$ proves \eqref{eq:small-p-defect}.
\end{proof}

\begin{proof}[Proof of part~\textup{(i)} of Theorem~\ref{thm:endpoint}]
By Lemma~\ref{lem:averaging},
$\lim_{n\to\infty}\frac{D_F(n)}{N(F,K_n)}=\eta_F$.
Applying \eqref{eq:small-p-defect} to $G_n$ gives
\[
  \frac{D_F(n)}{N(F,K_n)}-p_n
  \le
  \frac{D_F(G_n)}{N(F,K_n)}
  \le
  \frac{D_F(n)}{N(F,K_n)}.
\]
Since $\lim_{n\to\infty}p_n=0$, the first conclusion follows. Dividing \eqref{eq:small-p-bounds} by $N(F,K_n)$ gives
\[
  p_n\frac{D_F(n)}{N(F,K_n)}
  \le
  \frac{\CG_{F,p_n}(n)}{N(F,K_n)}
  \le
  p_n\frac{D_F(n)}{N(F,K_n)}+p_n^2.
\]
This is $\eta_Fp_n+o(p_n)$.
\end{proof}

\subsection{The endpoint near one}

Let $\overline e(G):=\binom n2-e(G)$.

\begin{lem}\label{lem:near-one}
Let $n\ge v(F)$ and $q\in(0,1)$. Uniformly over all $n$-vertex graphs $G$,
\begin{equation}\label{eq:near-one-expansion}
  \Phi_{F,1-q}(G)
  =N(F,K_n)-N(F,G)
  -q\,c_F(n)\overline e(G)
  +O_F\bigl(q^2N(F,K_n)\bigr),
\end{equation}
where
\[
  c_F(n):=\frac{2e(F)(n-2)_{v(F)-2}}{|\Aut(F)|}.
\]
\end{lem}

\begin{proof}
For $1\le j\le e(F)$, the binomial theorem gives
$(1-q)^j=1-jq+R_j(q)$,
where $|R_j(q)|\le C_Fq^2$ for a constant depending only on $e(F)$. Proposition~\ref{prop:polynomial} gives
\[
\begin{aligned}
  \Phi_{F,1-q}(G)
  &=\sum_{j=1}^{e(F)}A_j(F,G)
    -q\sum_{j=1}^{e(F)} jA_j(F,G)
    +O_F\bigl(q^2N(F,K_n)\bigr)\\
  &=N(F,K_n)-N(F,G)
    -q\sum_{j=1}^{e(F)} jA_j(F,G)
    +O_F\bigl(q^2N(F,K_n)\bigr).
\end{aligned}
\]
It remains to compute the middle sum. Count pairs $(\varphi,e)$, where $\varphi$ is a potential copy and $e\in E(F)$ is mapped to a non-edge of $G$. Choose $e$ in $e(F)$ ways, choose the ordered images of its endpoints in $2\overline e(G)$ ways, and inject the remaining $v(F)-2$ vertices into the remaining $n-2$ vertices. Before quotienting by automorphisms, a potential copy with $j$ missing required edges is counted exactly $j|\Aut(F)|$ times. Hence
\begin{equation}\label{eq:missing-edge-sum}
  \sum_{j=1}^{e(F)} jA_j(F,G)
  =\frac{2e(F)(n-2)_{v(F)-2}}{|\Aut(F)|}\overline e(G)
  =c_F(n)\overline e(G).
\end{equation}
Combining this identity with $N(F,K_n)=(n)_{v(F)}/|\Aut(F)|$ gives
\begin{equation}\label{eq:near-one-normalisation}
  \frac{c_F(n)\overline e(G)}{N(F,K_n)}
  =e(F)\frac{\overline e(G)}{\binom n2}.
\end{equation}
Substitution of \eqref{eq:missing-edge-sum} into the preceding expansion proves \eqref{eq:near-one-expansion} and completes the proof of the lemma.
\end{proof}

\begin{proof}[Proof of part~\textup{(ii)} of Theorem~\ref{thm:endpoint}]
Write $p_n=1-q_n$, where $\lim_{n\to\infty}q_n=0$. Let $G_n$ maximise $\Phi_{F,p_n}$ among all $n$-vertex graphs, and let $H_n$ be an $F$-free graph with $e(H_n)=\ex(n,F)$.
Every potential copy of $F$ in $H_n$ is missing between one and $e(F)$ required edges. Therefore
\[
  \Phi_{F,p_n}(H_n)\ge p_n^{e(F)}N(F,K_n).
\]
On the other hand,
\[
  \Phi_{F,p_n}(G_n)
  \le N(F,K_n)-N(F,G_n),
\]
because every potential copy not already present contributes at most one. Extremality gives
\[
  N(F,G_n)
  \le\bigl(1-p_n^{e(F)}\bigr)N(F,K_n)
  =O_F\bigl(q_nN(F,K_n)\bigr).
\]
In particular, $N(F,G_n)=o(n^{v(F)})$.

By the graph removal lemma, there is an $F$-free graph $J_n$ obtained from $G_n$ by deleting $o(n^2)$ edges. See Fox \cite{Fox}. Hence
\[
  e(G_n)\le\ex(n,F)+o(n^2).
\]

Since $G_n$ is extremal, $\Phi_{F,p_n}(G_n)\ge\Phi_{F,p_n}(H_n)$. Apply \eqref{eq:near-one-expansion} to both graphs and cancel $N(F,K_n)$. Since $N(F,H_n)=0$ and
\[
  \overline e(G_n)-\overline e(H_n)
  =\ex(n,F)-e(G_n),
\]
we obtain
\begin{equation}\label{eq:near-one-comparison}
  N(F,G_n)+q_nc_F(n)\bigl(\ex(n,F)-e(G_n)\bigr)
  \le O_F\bigl(q_n^2N(F,K_n)\bigr).
\end{equation}
If $e(G_n)\le\ex(n,F)$, discarding the first non-negative term gives
\[
  \ex(n,F)-e(G_n)=O_F(q_nn^2).
\]
If $e(G_n)>\ex(n,F)$, the preceding removal estimate gives
\[
  e(G_n)-\ex(n,F)=o(n^2).
\]
Thus, in both cases,
\[
  e(G_n)=\ex(n,F)+o(n^2).
\]
Substituting this estimate back into \eqref{eq:near-one-comparison} gives
\[
\begin{aligned}
  N(F,G_n)
  &\le O_F\bigl(q_n^2N(F,K_n)\bigr)
      +q_nc_F(n)o(n^2)\\
  &=o\bigl(q_nN(F,K_n)\bigr).
\end{aligned}
\]

Since $G_n$ is extremal, $\CG_{F,p_n}(n)=\Phi_{F,p_n}(G_n)$. Using \eqref{eq:near-one-expansion} and \eqref{eq:near-one-normalisation}, we obtain
\[
\begin{aligned}
  \frac{\CG_{F,p_n}(n)}{N(F,K_n)}
  &=1-\frac{N(F,G_n)}{N(F,K_n)}
    -e(F)q_n\frac{\overline e(G_n)}{\binom n2}
    +O_F(q_n^2)\\
  &=1-e(F)\bigl(1-\pi(F)\bigr)q_n+o(q_n).
\end{aligned}
\]

Finally, suppose that $\chi(F)=k+1\ge3$. Since $J_n$ is obtained from $G_n$ by deleting $o(n^2)$ edges, the estimate $e(G_n)=\ex(n,F)+o(n^2)$ gives
$e(J_n)=\ex(n,F)-o(n^2)$.
By the Erd\H{o}s--Simonovits stability theorem (see \cite{FurediStability}), $J_n$ differs from a complete $k$-partite graph in $o(n^2)$ edges. Its edge count is asymptotically maximal, so its part sizes are $n/k+o(n)$. That complete $k$-partite graph differs from $T_k(n)$ in $o(n^2)$ edges. Since $G_n$ and $J_n$ differ in $o(n^2)$ edges, the same conclusion holds for $G_n$.
\end{proof}

\begin{cor}\label{cor:endpoint-density}
For every fixed graph $F$, we have $\lim_{p\downarrow0}\gamma_F(p)/p=\eta_F$ and $\lim_{q\downarrow0}(1-\gamma_F(1-q))/q=e(F)(1-\pi(F))$. Moreover, $\gamma_F(p)=\eta_Fp+O_F(p^2)$ for all sufficiently small $p>0$.
\end{cor}

\begin{proof}
The first limit and the error bound follow from Lemma~\ref{lem:small-p} after division by $N(F,K_n)$ and passage to the limit.

For the second limit, choose any positive decreasing sequence $(q_i)$ with $\lim_{i\to\infty}q_i=0$. By the definition of $\gamma_F(1-q_i)$, choose a strictly increasing sequence $n_i$ such that
\[
  \left|
  \frac{\CG_{F,1-q_i}(n_i)}{N(F,K_{n_i})}
  -\gamma_F(1-q_i)
  \right|\le q_i^2.
\]
Apply part~\textup{(ii)} of Theorem~\ref{thm:endpoint} to $(n_i,1-q_i)$. This gives $\lim_{i\to\infty}(1-\gamma_F(1-q_i))/q_i=e(F)(1-\pi(F))$. Since $(q_i)$ was arbitrary, the second limit follows.
\end{proof}

\section{A fixed completion probability}\label{sec:fixed}

Let $p\in(0,1)$ be fixed. We first expand the graphon functional over the edge subsets of $F$. For $A\subseteq E(F)$, let $F_A$ be the spanning subgraph of $F$ with edge set $A$. Isolated vertices do not affect homomorphism density, so $t(F_A,W)$ depends only on the non-isolated part of $F_A$.

\begin{lem}\label{lem:alpha-expansion}
For every graphon $W$,
\[
  t(F,W_p)
  =\sum_{A\subseteq E(F)}
  p^{e(F)-|A|}(1-p)^{|A|}t(F_A,W).
\]
\end{lem}

\begin{proof}
Recall from \eqref{eq:completion-graphon} that, for each edge $uv\in E(F)$,
\[
  W_p(x_u,x_v)
  =p+(1-p)W(x_u,x_v).
\]
Consequently, the definition \eqref{eq:hom-density} gives the explicit formula
\[
  t(F,W_p)
  =\int_{[0,1]^{V(F)}}
   \prod_{uv\in E(F)}
   \bigl(p+(1-p)W(x_u,x_v)\bigr)\,d\mathbf x.
\]
Expand the product over the $e(F)$ edges of $F$. The set $A$ records the edges for which the term $(1-p)W(x_u,x_v)$ is selected. The remaining $e(F)-|A|$ edges contribute $p$, so the coefficient is $p^{e(F)-|A|}(1-p)^{|A|}$. The integral of the resulting product is $t(F_A,W)$.
\end{proof}

Define
\[
  h_{m,p}(x):=
  \bigl(p+(1-p)x\bigr)^m-x^m,
  \qquad 0\le x\le1.
\]

\begin{lem}\label{lem:one-variable}
Let $m\ge2$ and $p\in(0,1)$. The function $h_{m,p}$ has a unique maximum on $[0,1]$, attained at $x=\rho_m(p)$ defined in \eqref{eq:rho-def}. Its maximum value is $\Lambda_m(p)$ defined in \eqref{eq:Lambda-def}.
\end{lem}

\begin{proof}
Differentiation gives
\[
  h_{m,p}'(x)
  =m(1-p)\bigl(p+(1-p)x\bigr)^{m-1}
   -mx^{m-1}.
\]
The equation $h_{m,p}'(x)=0$ is equivalent to $x=(1-p)^{1/(m-1)}\bigl(p+(1-p)x\bigr)$.
Solving for $x$ gives $x=\rho_m(p)$. The function $x\mapsto x/(p+(1-p)x)$ is strictly increasing on $[0,1]$. Hence the derivative changes sign exactly once. It is positive at $0$ and negative at $1$, so the critical point is the unique maximum.

At the critical point, let $y:=p+(1-p)\rho_m(p)$. Then $\rho_m(p)=(1-p)^{1/(m-1)}y$, and substitution in the definition of $y$ gives
$y=\frac{p}{1-(1-p)^{m/(m-1)}}$.
Therefore
\[
\begin{aligned}
  h_{m,p}(\rho_m(p))
  &=y^m-\bigl((1-p)^{1/(m-1)}y\bigr)^m\\
  &=y^m\bigl(1-(1-p)^{m/(m-1)}\bigr)\\
  &=\frac{p^m}
  {\bigl(1-(1-p)^{m/(m-1)}\bigr)^{m-1}}
  =\Lambda_m(p).
\end{aligned}
\]
\end{proof}

\begin{proof}[Proof of Theorem~\ref{thm:dominating}]
Let $W$ be a graphon and set $x:=t(F,W)^{1/m}$. 
If $A\ne\varnothing$, then $F_A$ is a subgraph of $F$ with $|A|$ edges after isolated vertices are deleted. Since $F$ is dominating,
we have $t(F_A,W)\le x^{|A|}$. For $A=\varnothing$, one has $t(F_A,W)=1$. Lemma~\ref{lem:alpha-expansion} therefore gives
$t(F,W_p) \le\sum_{A\subseteq E(F)} p^{m-|A|}(1-p)^{|A|}x^{|A|} =\bigl(p+(1-p)x\bigr)^m$.
Subtracting $t(F,W)=x^m$ and recalling \eqref{eq:psi-def}, we obtain
\[
  \Psi_{F,p}(W)
  =t(F,W_p)-t(F,W)
  \le h_{m,p}(x)
  \le\Lambda_m(p)
\]
by Lemma~\ref{lem:one-variable}.

For the constant graphon $W\equiv\rho_m(p)$, every graph $H$ satisfies $t(H,W)=\rho_m(p)^{e(H)}$.
Thus both inequalities above are equalities, and $W$ is extremal.

Suppose now that $W$ is extremal. Then equality holds in the chain
\[
  \Psi_{F,p}(W)
  \le h_{m,p}(x)
  \le\Lambda_m(p).
\]
The uniqueness in Lemma~\ref{lem:one-variable} gives $x=\rho_m(p)$, and hence $t(F,W)=\rho_m(p)^m$. All coefficients in Lemma~\ref{lem:alpha-expansion} are strictly positive. Therefore equality in the first inequality forces $t(F_A,W)=x^{|A|}$ for every non-empty $A\subseteq E(F)$. Taking $A$ to be a single edge gives $t(K_2,W)=x=\rho_m(p)$.
\end{proof}

Recall that $F$ is dominating if $t(H,W)^{1/e(H)}\le t(F,W)^{1/e(F)}$ for every graphon $W$ and every $H\subseteq F$ with $e(H)\ge1$. It is forcing if $t(K_2,W)=\rho$ and $t(F,W)=\rho^{e(F)}$, where $0<\rho<1$, imply $W\equiv\rho$ almost everywhere.

\begin{cor}\label{cor:forcing}
Let $F$ be dominating and forcing, and let $m=e(F)\ge2$. For every $p\in(0,1)$, the constant graphon $W\equiv\rho_m(p)$ is the unique extremal graphon. Consequently, a graph sequence $(G_n)$ is asymptotically extremal if and only if it is quasirandom of density $\rho_m(p)$.
\end{cor}

\begin{proof}
By Theorem~\ref{thm:dominating}, every extremal graphon $W$ satisfies
\[
  t(K_2,W)=\rho_m(p)
  \quad\text{and}\quad
  t(F,W)=\rho_m(p)^m.
\]
The forcing property gives $W\equiv\rho_m(p)$ almost everywhere. Conversely, the constant graphon is extremal by Theorem~\ref{thm:dominating}.

Let $(G_n)$ be asymptotically extremal. If it were not quasirandom of the stated density, a subsequence of its graphons would stay at cut distance at least some $\varepsilon>0$ from the constant graphon $\rho_m(p)$. By compactness, this subsequence would have a cut-convergent further subsequence with a limit $W$ satisfying $\delta_{\square}(W,\rho_m(p))\ge\varepsilon$. Lemma~\ref{lem:graphon-variational} would make $W$ extremal, while the first part of the proof gives $W=\rho_m(p)$ almost everywhere, a contradiction. The converse follows from continuity of $\Psi_{F,p}$.
\end{proof}

\label{sec:bipartite}

Hatami \cite{Hatami} proved that complete bipartite graphs and even cycles are weakly norming. Every weakly norming graph is dominating. See Hatami \cite{Hatami} and Conlon and Lee \cite{ConlonLee}. Conlon and Lee also record the classical fact that every path of even length is dominating. Chung, Graham, and Wilson \cite{CGW} proved that every even cycle is forcing, and Skokan and Thoma \cite{SkokanThoma} proved that $K_{s,t}$ is forcing whenever $s,t\ge2$.

These results and Corollary~\ref{cor:forcing} give the quasirandom cases of Theorem~\ref{thm:bipartite}. We include the equality arguments for stars and paths because their extremal graphons are not necessarily constant.

\begin{cor}\label{cor:complete-bipartite}
Let $p\in(0,1)$.
\begin{enumerate}[label=\textup{(\roman*)}]
\item If $s,t\ge2$, then
$\gamma_{K_{s,t}}(p)=\Lambda_{st}(p)$,
and the unique extremal graphon is $W\equiv\rho_{st}(p)$.
\item If $\ell\ge2$, then
$\gamma_{C_{2\ell}}(p)=\Lambda_{2\ell}(p)$,
and the unique extremal graphon is $W\equiv\rho_{2\ell}(p)$.
\end{enumerate}
\end{cor}

\begin{proof}
Complete bipartite graphs and even cycles are weakly norming and hence dominating. The value follows from Theorem~\ref{thm:dominating}. The cited forcing results and Corollary~\ref{cor:forcing} give uniqueness.
\end{proof}

For a graphon $W$, define its degree function by
$d_W(x):=\int_0^1W(x,y)\,dy$.

\begin{lem}\label{lem:star}
Let $t\ge2$ and $p\in(0,1)$. A graphon $W$ is extremal for $K_{1,t}$ if and only if
$d_W(x)=\rho_t(p)$
for almost every $x$.
\end{lem}

\begin{proof}
The centre of $K_{1,t}$ is unique. Integrating first over the leaves gives
\[
  t(K_{1,t},W)=\int_0^1d_W(x)^t\,dx.
\]
The degree function of $W_p$ is
\[
  d_{W_p}(x)=p+(1-p)d_W(x).
\]
Hence
$\Psi_{K_{1,t},p}(W) =\int_0^1h_{t,p}(d_W(x))\,dx$.
By Lemma~\ref{lem:one-variable}, the integrand is at most $\Lambda_t(p)$, with equality if and only if its argument is $\rho_t(p)$. Therefore
\[
  \Psi_{K_{1,t},p}(W)\le\Lambda_t(p),
\]
and equality holds exactly when $d_W(x)=\rho_t(p)$ almost everywhere.
\end{proof}

Thus the star problem has many non-quasirandom extremal graphons. Any regular graphon of the required density is extremal.

\begin{lem}\label{lem:path-regular}
Let $\ell\ge1$, set $m:=2\ell$, and let $p\in(0,1)$. A graphon $W$ is extremal for $P_{m+1}$ if and only if it is $\rho_m(p)$-regular.
\end{lem}

\begin{proof}
Set $\rho:=\rho_m(p)$. The path $P_{m+1}$ has even length $m$ and is dominating. By Theorem~\ref{thm:dominating}, every extremal graphon $W$ satisfies $t(K_2,W)=\rho$ and $t(P_{m+1},W)=\rho^m$. Since $P_3\subseteq P_{m+1}$, the definition of domination gives
\[
  \int_0^1 d_W(x)^2\,dx
  =t(P_3,W)
  \le t(P_{m+1},W)^{2/m}
  =\rho^2.
\]
Also, $\int_0^1d_W(x)\,dx=t(K_2,W)=\rho$. Hence $0\le\int_0^1(d_W(x)-\rho)^2\,dx=\int_0^1d_W(x)^2\,dx-\rho^2\le0$. Thus $d_W(x)=\rho$ for almost every $x$.

Conversely, suppose that $W$ is $\rho_m(p)$-regular. Every subgraph of a path is a forest. We claim that $t(H,W)=\rho_m(p)^{e(H)}$ for every forest $H$. This follows by induction on $e(H)$. If $H$ has no edges, the density is one. Otherwise choose a leaf $v$ with neighbour $u$. Integrating first over $x_v$ gives
\[
  t(H,W)=\int_{[0,1]^{V(H)\setminus\{v\}}}
  d_W(x_u)
  \prod_{ab\in E(H-v)}W(x_a,x_b)\,d\mathbf x
  =\rho_m(p)t(H-v,W).
\]
Thus deleting $v$ produces the same assertion for a forest with one fewer edge, and the induction gives the claimed formula.

Apply this to every spanning subgraph $F_A$ in Lemma~\ref{lem:alpha-expansion}. We obtain
\[
\begin{aligned}
  \Psi_{P_{m+1},p}(W)
  &=\sum_{A\subseteq E(P_{m+1})}
    p^{m-|A|}(1-p)^{|A|}
    \rho_m(p)^{|A|}
    -\rho_m(p)^m\\
  &=h_{m,p}(\rho_m(p))
  =\Lambda_m(p).
\end{aligned}
\]
Hence $W$ is extremal.
\end{proof}

\begin{proof}[Proof of Theorem~\ref{thm:bipartite}]
Parts~\textup{(i)} and \textup{(ii)} follow from Corollaries~\ref{cor:forcing} and \ref{cor:complete-bipartite}. Indeed, the finite discrepancy condition in the definition of quasirandomness is exactly convergence of the step graphons to the relevant constant graphon in cut distance.

For parts~\textup{(iii)} and \textup{(iv)}, note that the degree function of the step graphon of $G_n$ equals $d_{G_n}(v)/n$ on the interval corresponding to $v$. Hence
\[
  \int_0^1|d_{W_{G_n}}(x)-\rho|\,dx
  =\frac1n\sum_{v\in V(G_n)}
   \left|\frac{d_{G_n}(v)}n-\rho\right|.
\]
For bounded kernels $U,V$, the degree functions satisfy
\[
  \|d_U-d_V\|_{L^1}\le2\|U-V\|_{\square}.
\]
Indeed, each of the positive and negative parts of $d_U-d_V$ has integral at most $\|U-V\|_{\square}$, by taking the second set in the cut norm to be $[0,1]$. Since $W\mapsto\int_0^1|d_W(x)-\rho|\,dx$ is invariant under measure-preserving relabelling, it is continuous in cut distance.

If $(G_n)$ is asymptotically extremal, every cut-convergent subsequence has an extremal graphon limit by \eqref{eq:gain-graphon-comparison}. Lemmas~\ref{lem:star} and \ref{lem:path-regular} show that every such limit is $\rho$-regular, so the displayed degree deviation tends to zero. Conversely, if the degree deviation tends to zero, every graphon limit is $\rho$-regular and is therefore extremal by the same two lemmas. Continuity of $\Psi_{F,p}$ then makes $(G_n)$ asymptotically extremal. The value in every case follows from Theorem~\ref{thm:dominating}.
\end{proof}

\begin{rem}\label{rem:odd-path}
The path $P_{2\ell}$ has odd length $2\ell-1$ and is not dominating when $\ell\ge2$. To see this, let $W$ be the complete bipartite graphon with part measures $a$ and $1-a$, where $0<a<1$ and $a\ne1/2$, and set $z:=a(1-a)<1/4$. Then
\[
  t(P_{2\ell},W)=2z^\ell
  \quad\text{and}\quad
  t(P_{2\ell-1},W)=z^{\ell-1}.
\]
If $P_{2\ell}$ dominated its subpath $P_{2\ell-1}$, we would have
\[
  z^{1/2}
  =t(P_{2\ell-1},W)^{1/(2\ell-2)}
  \le t(P_{2\ell},W)^{1/(2\ell-1)}
  =2^{1/(2\ell-1)}z^{\ell/(2\ell-1)}.
\]
After raising both sides to the power $2(2\ell-1)$, this inequality becomes $z\ge1/4$, a contradiction. Thus Theorem~\ref{thm:dominating} does not apply. It is natural to ask whether the value is nevertheless $\Lambda_{2\ell-1}(p)$ and whether the extremal graphons are exactly the $\rho_{2\ell-1}(p)$-regular graphons. The first case not settled by our results is $P_4$.
\end{rem}

\section{Counting cliques}\label{sec:cliques}

Throughout this section, assume $r\ge3$, $n\ge r$, and $p\in(0,1)$.

\subsection{Exact multipartite reduction}\label{sec:cloning}

For $r\ge3$, write
$\Phi_{r,p}:=\Phi_{K_r,p}$.
Let $G$ be an $n$-vertex graph and set $H:=\overline G$. For $S\subseteq V(H)$, write $e_H(S):=e(H[S])$. Define $h_p(0):=0$ and $h_p(t):=p^t$ for $t\ge1$.
Then
\[
  \Phi_{r,p}(G)=\cQ_{r,p}(H),
  \qquad
  \cQ_{r,p}(H):=
  \sum_{S\in\binom{V(H)}r}h_p(e_H(S)).
\]
Indeed, $e_H(S)$ is the number of edges missing from $G[S]$.

We call adjacent vertices $u,v$ of a graph true twins if they have the same neighbours outside $\{u,v\}$. Let $uv\in E(H)$. Define $H_{u\to v}$ by retaining $uv$, leaving all edges not incident with $u$ unchanged, and setting
$uw\in E(H_{u\to v})$ if and only if $vw\in E(H)$
for every $w\notin\{u,v\}$. Thus $u$ becomes a true twin of $v$. Define $H_{v\to u}$ symmetrically.

\begin{lem}\label{lem:cloning}
Let $r\ge3$, $n\ge r$, and $uv\in E(H)$. Then
\[
  \cQ_{r,p}(H_{u\to v})+
  \cQ_{r,p}(H_{v\to u})
  \ge2\cQ_{r,p}(H).
\]
If $n\ge r+1$, equality implies that
$|N_H(u)\cap S|=|N_H(v)\cap S|$
for every $(r-2)$-set $S\subseteq V(H)\setminus\{u,v\}$.
\end{lem}

\begin{proof}
Partition the $r$-sets according to their intersection with $\{u,v\}$.

An $r$-set containing neither $u$ nor $v$ is unchanged in both cloned graphs. Now fix an $(r-1)$-set $R\subseteq V(H)\setminus\{u,v\}$. Set
\[
  a:=e_H(R),
  \qquad
  d_u:=|N_H(u)\cap R|,
  \qquad
  d_v:=|N_H(v)\cap R|.
\]
The two sets $R\cup\{u\}$ and $R\cup\{v\}$ contribute
$h_p(a+d_u)+h_p(a+d_v)$
in $H$. Across the two cloned graphs their total contribution is
$2h_p(a+d_u)+2h_p(a+d_v)$,
which is exactly twice the original total.

It remains to consider sets containing both $u$ and $v$. Fix an $(r-2)$-set $S\subseteq V(H)\setminus\{u,v\}$, and set
\[
  b:=e_H(S),
  \qquad
  e_u:=|N_H(u)\cap S|,
  \qquad
  e_v:=|N_H(v)\cap S|.
\]
Since $uv\in E(H)$, the relevant edge counts are
$b+1+e_u+e_v, \quad b+1+2e_v, \quad b+1+2e_u$
in $H$, $H_{u\to v}$, and $H_{v\to u}$, respectively. All three numbers are positive. The contribution to the difference between the left side and the right side is
$p^{b+1+2e_u}+p^{b+1+2e_v} -2p^{b+1+e_u+e_v} =p^{b+1}\bigl(p^{e_u}-p^{e_v}\bigr)^2\ge0$.
Summing over all $r$-sets proves the inequality. Equality holds only if $e_u=e_v$ for every $(r-2)$-set $S$.
\end{proof}

\begin{lem}\label{lem:subset-sums}
Let $X$ be a set of size $N$, let $1\le k\le N-1$, and let $(a_x)_{x\in X}$ be real numbers. If
$\sum_{x\in R}a_x=0$
for every $k$-set $R\subseteq X$, then $a_x=0$ for every $x\in X$.
\end{lem}

\begin{proof}
Take distinct $x,y\in X$. Since $k\le N-1$, there is a $(k-1)$-set $T\subseteq X\setminus\{x,y\}$. Subtracting the equations for $T\cup\{x\}$ and $T\cup\{y\}$ gives $a_x=a_y$. Thus all $a_x$ are equal to a common number $a$. The sum over any $k$-set is $ka=0$, so $a=0$.
\end{proof}

\begin{lem}\label{lem:cluster}
Suppose that $n\ge r+1$ and that $H$ maximises $\cQ_{r,p}$. Then the endpoints of every edge of $H$ are true twins. Consequently, every connected component of $H$ is complete.
\end{lem}

\begin{proof}
Fix $uv\in E(H)$. Maximality gives
\[
  \cQ_{r,p}(H_{u\to v})\le\cQ_{r,p}(H),
  \qquad
  \cQ_{r,p}(H_{v\to u})\le\cQ_{r,p}(H).
\]
Lemma~\ref{lem:cloning} forces equality. For $w\in X:=V(H)\setminus\{u,v\}$, set
\[
  a_w:=\ind_{\{uw\in E(H)\}}-
  \ind_{\{vw\in E(H)\}}.
\]
The equality condition in Lemma~\ref{lem:cloning} says that
$\sum_{w\in R}a_w=0$
for every $(r-2)$-set $R\subseteq X$. Since
$1\le r-2\le |X|-1$,
Lemma~\ref{lem:subset-sums} gives $a_w=0$ for all $w\in X$. Thus $u$ and $v$ are true twins.

If $uv,vw\in E(H)$ and $u\ne w$, then $u$ and $v$ are true twins, so $uw\in E(H)$. Hence adjacency is transitive inside every connected component. Every component is therefore complete.
\end{proof}

\begin{prop}\label{prop:complete-multipartite}
Let $r\ge3$, $n\ge r$, and $p\in(0,1)$. Every graph maximising $\Phi_{r,p}$ is complete multipartite.
\end{prop}

\begin{proof}
Let $G$ maximise $\Phi_{r,p}$ and set $H=\overline G$. Then $H$ maximises $\cQ_{r,p}$.

If $n\ge r+1$, Lemma~\ref{lem:cluster} shows that $H$ is a disjoint union of complete graphs. Hence $G$ is complete multipartite.

If $n=r$, there is only one $r$-set. The value of $\cQ_{r,p}(H)$ is $h_p(e(H))$. Since $0<p<1$, this is maximised exactly when $e(H)=1$. Such a graph is a disjoint union of one copy of $K_2$ and isolated vertices, so its complement is complete multipartite.
\end{proof}

\subsection{Finite balancing}\label{sec:finite-balancing}

By Proposition~\ref{prop:complete-multipartite}, it remains to optimise over complete multipartite graphs. For an integer $a\ge0$, define
\[
  A_a(z):=\sum_{j=0}^a\binom ajp^{\binom j2}z^j.
\]

\begin{lem}\label{lem:finite-generating}
Let $G=K_{n_1,\ldots,n_s}$, where $n_1+\cdots+n_s=n$. Then
\[
  \Phi_{r,p}(G)
  =[z^r]\left(
  \prod_{i=1}^sA_{n_i}(z)
  -\prod_{i=1}^s(1+n_i z)
  \right).
\]
\end{lem}

\begin{proof}
Choose an $r$-set and let $a_i$ be the number of its vertices in the $i$-th part. The number of such sets is
$\prod_{i=1}^s\binom{n_i}{a_i}$.
The missing edges are precisely the pairs contained in a common part, so their number is $\sum_{i=1}^s\binom{a_i}{2}$. If this number is positive, the local contribution is $p^{\sum_i\binom{a_i}{2}}$.
The coefficient of $z^r$ in $\prod_iA_{n_i}(z)$ sums these quantities over all vectors $(a_1,\ldots,a_s)$ with total $r$, including the collision-free vectors with every $a_i\le1$. The latter vectors correspond to copies of $K_r$ already present in $G$ and must contribute zero. Their number is the coefficient of $z^r$ in $\prod_i(1+n_i z)$. Subtracting proves the formula.
\end{proof}
\begin{lem}[\cite{BoasEntire}]
\label{lem:hadamard-factorisation}
Let $f$ be an entire function of order $\rho(f)<1$, and suppose that
$f(0)\ne0$. Let $z_1,z_2,\ldots$ be the non-zero zeros of $f$, listed
with multiplicity. Then
\[
  \sum_{\nu\ge1}\frac{1}{|z_\nu|}<\infty,
  \qquad f(z)=f(0)\prod_{\nu\ge1}\left(1-\frac{z}{z_\nu}\right),
\]
where the product converges absolutely and locally uniformly on
$\mathbb C$. The empty product is understood to be $1$.
\end{lem}

We use the deformed exponential
$D_p(z):=\sum_{j=0}^{\infty}p^{\binom j2}\frac{z^j}{j!}$.

\begin{lem}\label{lem:deformed-product}
For every $p\in(0,1)$, the function $D_p$ is entire of order zero. There are positive numbers $\lambda_1,\lambda_2,\ldots$ such that
\[
  \sum_{\nu\ge1}\frac1{\lambda_\nu}<\infty
  \qquad\text{and}\qquad
  D_p(z)=\prod_{\nu\ge1}
  \left(1+\frac z{\lambda_\nu}\right),
\]
where the product converges locally uniformly on $\mathbb C$.
\end{lem}

\begin{proof}
Write $p=e^{-c}$ with $c>0$. Throughout this proof, $C_p>0$ denotes a constant depending only on $p$; its value may change from line to line. Since the coefficients of $D_p$ are non-negative,
\[
  M_p(R):=\max_{|z|=R}|D_p(z)|\le D_p(R).
\]
For all sufficiently large $j$,
\[
  -c\binom j2-\log(j!)\le-\frac c3j^2.
\]
After increasing $C_p$ to cover the finitely many remaining values of $j$, for $R\ge2$ and $L:=\log R$ we obtain
\[
\begin{aligned}
  D_p(R)
  &\le C_p\sum_{j\ge0}
  \exp\left(-\frac c3j^2+jL\right)\\
  &=C_p\exp\left(\frac{3L^2}{4c}\right)
  \sum_{j\ge0}\exp\left[-\frac c3
  \left(j-\frac{3L}{2c}\right)^2\right]\\
  &\le C_p\exp\bigl(C_p(\log R)^2\bigr).
\end{aligned}
\]
The last Gaussian sum is bounded uniformly in its centre. The order of a non-constant entire function $f$ is
\[
  \rho(f):=\limsup_{R\to\infty}
  \frac{\log\log\max_{|z|=R}|f(z)|}{\log R}.
\]
The preceding estimate gives $\log M_p(R)=O_p((\log R)^2)$, and hence $\rho(D_p)=0$.

It is known that all zeros of $D_p$ are simple, real, and negative; see Wang and Zhang \cite{WangZhang} and the references therein. Write them as $-\lambda_1,-\lambda_2,\ldots$, with $\lambda_\nu>0$. Since $D_p$ has order zero, the exponent of convergence of its zeros is zero, so $\sum_\nu\lambda_\nu^{-1}<\infty$. Hadamard factorisation (Lemma \ref{lem:hadamard-factorisation}) therefore has genus zero and no non-constant exponential factor. Finally, $D_p(0)=1$ fixes the constant factor and gives the stated product.
\end{proof}

The next identity converts a pair of finite parts into a polynomial in their product.

\begin{lem}\label{lem:finite-pair-expansion}
For every $j,k\ge0$, there is a polynomial
\[
  R_{j,k}(z)=\sum_{h=0}^k r_{j,k,h}z^{2j+h},
  \qquad r_{j,k,h}>0,
\]
such that, for all integers $a,b\ge0$ and $t:=a+b$,
\[
  A_a(z)A_b(z)
  =\sum_{j=0}^{\min\{a,b\}}
  (a)_j(b)_jR_{j,t-2j}(z).
\]
\end{lem}

\begin{proof}
The relevant double series is absolutely convergent for all $x,z\in\mathbb C$, since
\[
  \sum_{a\ge0}\sum_{j=0}^a
  \left|\binom ajp^{\binom j2}z^j\frac{x^a}{a!}\right|
  \le \sum_{a\ge0}\frac{(|x|(1+|z|))^a}{a!}<\infty.
\]
We may therefore exchange the two sums. Substituting $m=a-j$ gives
\[
\begin{aligned}
  \sum_{a=0}^{\infty}A_a(z)\frac{x^a}{a!}
  &=\sum_{a\ge0}\sum_{j=0}^a
    \binom ajp^{\binom j2}z^j\frac{x^a}{a!}\\
  &=\sum_{j,m\ge0}p^{\binom j2}
    \frac{(xz)^j}{j!}\frac{x^m}{m!}\\
  &=e^xD_p(xz).
\end{aligned}
\]
Lemma~\ref{lem:deformed-product} gives $\sum_\nu\lambda_\nu^{-1}<\infty$. Hence the following products converge absolutely and locally uniformly, so they may be combined factor by factor:
\[
\begin{aligned}
  e^{x+y}D_p(xz)D_p(yz)
  &=e^{x+y}\prod_{\nu\ge1}
  \left(1+\frac{xz}{\lambda_\nu}\right)
  \left(1+\frac{yz}{\lambda_\nu}\right)\\
  &=e^{x+y}\prod_{\nu\ge1}
  \left(1+\frac{(x+y)z}{\lambda_\nu}
  +\frac{xyz^2}{\lambda_\nu^2}\right).
\end{aligned}
\]
Expanding the last expression in the two symmetric quantities $xy$ and $x+y$, define $R_{j,k}(z)$ by
\[
  e^{x+y}D_p(xz)D_p(yz)
  =\sum_{j,k\ge0}R_{j,k}(z)(xy)^j\frac{(x+y)^k}{k!}.
\]
To obtain $Q^jT^kz^{2j+h}$ in the corresponding product in independent variables $Q,T,z$, one chooses the $Qz^2/\lambda_\nu^2$ term from $j$ factors, the $Tz/\lambda_\nu$ term from $h$ further factors, and $T^{k-h}/(k-h)!$ from $e^T$. Thus $0\le h\le k$, no other power of $z$ occurs, and
\[
  r_{j,k,h}
  =\frac{k!}{(k-h)!}
  \sum_{\substack{I,J\subseteq\mathbb N\text{ finite}\\
  |I|=j,\ |J|=h,\ I\cap J=\emptyset}}
  \prod_{\nu\in I}\frac1{\lambda_\nu^2}
  \prod_{\mu\in J}\frac1{\lambda_\mu}>0.
\]
The sum converges absolutely because $\sum_\nu\lambda_\nu^{-1}<\infty$. This proves both the asserted support and strict positivity. It also justifies the coefficientwise expansion of the locally uniformly convergent product.

On the other hand,
\[
  e^{x+y}D_p(xz)D_p(yz)
  =\sum_{a,b\ge0}A_a(z)A_b(z)
  \frac{x^a}{a!}\frac{y^b}{b!}.
\]
Fix $a,b$ and let $t=a+b$. In the first expansion, a term with index $j$ can contribute to $x^ay^b$ only when $k=t-2j$. Since
\[
  [x^{a-j}y^{b-j}]\frac{(x+y)^{t-2j}}{(t-2j)!}
  =\frac1{(a-j)!(b-j)!},
\]
its coefficient is
\[
  R_{j,t-2j}(z)
  \frac1{(a-j)!(b-j)!}.
\]
Multiplying by $a!b!$ and summing over $j$ gives the asserted identity.
\end{proof}

\begin{lem}\label{lem:H-convex}
Let $t,j$ be integers with $t\ge0$ and $2\le j\le\lfloor t/2\rfloor$. There is a convex function $H_{j,t}$ on
\[
  0\le q\le
  \left\lfloor\frac t2\right\rfloor
  \left\lceil\frac t2\right\rceil
\]
such that $(a)_j(b)_j=H_{j,t}(ab)$ for every integer pair $a+b=t$ with $a\ge b\ge0$.
\end{lem}

\begin{proof}
For $0\le h\le\lfloor t/2\rfloor$, set $\rho_h:=h(t-h)$. Define
\[
  H_{j,t}(q):=
  \begin{cases}
  0,&0\le q\le\rho_{j-1},\\[1mm]
  \displaystyle\prod_{h=0}^{j-1}(q-\rho_h),
  &\rho_{j-1}\le q\le\rho_{\lfloor t/2\rfloor}.
  \end{cases}
\]
Now fix an integer pair $a+b=t$ with $a\ge b\ge0$. For $0\le h\le j-1$,
\[
  (a-h)(b-h)=ab-h(a+b)+h^2=ab-\rho_h.
\]
Hence
\[
  (a)_j(b)_j
  =\prod_{h=0}^{j-1}(ab-\rho_h).
\]
If $b<j$, the left side is zero and $ab=\rho_b\le\rho_{j-1}$, so $H_{j,t}(ab)=0$. If $b\ge j$, then $ab=\rho_b\ge\rho_j>\rho_{j-1}$ and the displayed product is exactly $H_{j,t}(ab)$.

The function is constant on $[0,\rho_{j-1}]$. On the remaining interval, all factors are non-negative, and
\[
  H_{j,t}''(q)
  =\sum_{u\ne v}
  \prod_{\substack{0\le h\le j-1\\h\ne u,v}}
  (q-\rho_h)\ge0.
\]
At $q=\rho_{j-1}$, the left derivative is zero and the right derivative is
\[
  \prod_{h=0}^{j-2}(\rho_{j-1}-\rho_h)\ge0.
\]
Thus the derivative does not decrease at the joining point, and $H_{j,t}$ is convex.
\end{proof}

\begin{lem}\label{lem:pair-balancing}
Let $n\ge r\ge3$ and $p\in(0,1)$. Fix the sizes of all parts except two in a complete multipartite graph on $n$ vertices, and fix the sum $t$ of those two sizes. Among all integer pairs
\[
  a+b=t,\qquad a\ge b\ge0,
\]
the maximum of $\Phi_{r,p}$ is attained at one of
\[
  (t,0)
  \quad\text{or}\quad
  \left(\left\lceil\frac t2\right\rceil,
  \left\lfloor\frac t2\right\rfloor\right).
\]
If $r\ge4$ and $1\le b<\lfloor t/2\rfloor$, then one of these two pairs gives a strictly larger value.
\end{lem}

\begin{proof}
If $t\le1$, there is only one feasible pair, so the assertion is immediate. Assume that $t\ge2$. Let the fixed part sizes be $c_1,\ldots,c_\ell$, and set
\[
  U(z):=\prod_{i=1}^{\ell}A_{c_i}(z),
  \qquad
  V(z):=\prod_{i=1}^{\ell}(1+c_i z).
\]
These two polynomials do not depend on the split $t=a+b$. Lemma~\ref{lem:finite-generating} gives
\[
  \Phi_{r,p}
  =[z^r]\left(U(z)A_a(z)A_b(z)
  -V(z)(1+az)(1+bz)\right).
\]
By Lemma~\ref{lem:finite-pair-expansion}, and using $(1+az)(1+bz)=1+tz+abz^2$, this becomes
$\Phi_{r,p}=$ $[z^r]\bigl(U(z)$ $\sum_{j=0}^{\lfloor t/2\rfloor}(a)_j(b)_jR_{j,t-2j}(z)$ $-V(z)(1+tz+abz^2)\bigr)$.
Terms with $j>\min\{a,b\}$ vanish because one of the two falling factorials is zero. Separating the terms with $j=0$ and $j=1$ gives
\[
  \Phi_{r,p}=C_0+C_1ab+
  \sum_{j=2}^{\lfloor t/2\rfloor}
  C_j(a)_j(b)_j,
\]
where
\[
\begin{aligned}
  C_0&=[z^r]\bigl(U(z)R_{0,t}(z)-(1+tz)V(z)\bigr),\\
  C_1&=[z^r]\bigl(U(z)R_{1,t-2}(z)-z^2V(z)\bigr),\\
  C_j&=[z^r]U(z)R_{j,t-2j}(z)\ge0
  \qquad(2\le j\le\lfloor t/2\rfloor).
\end{aligned}
\]
The last inequality follows because both $U$ and $R_{j,t-2j}$ have non-negative coefficients. The sign of $C_1$ is not prescribed because of the subtraction of $z^2V(z)$.

For every $2\le j\le\lfloor t/2\rfloor$, choose the convex extension $H_{j,t}$ supplied by Lemma~\ref{lem:H-convex}. Since $C_j\ge0$, the function
\[
  C_0+C_1q+
  \sum_{j=2}^{\lfloor t/2\rfloor}C_jH_{j,t}(q)
\]
is convex on $0\le q\le\lfloor t/2\rfloor\lceil t/2\rceil$, and at each feasible pair it equals $\Phi_{r,p}$. A convex function on a closed interval attains its maximum at an endpoint. The endpoint $q=0$ corresponds to $(t,0)$, while the other endpoint corresponds to the balanced pair.

It remains to prove strictness. Suppose that $r\ge4$ and
$1\le b<\left\lfloor\frac t2\right\rfloor$.
Then $t\ge4$ and $q=ab$ lies strictly between the two endpoints. We show that $C_2>0$. Lemma~\ref{lem:finite-pair-expansion} gives $[z^{4+h}]R_{2,t-4}(z)>0$ for every $0\le h\le t-4$. The polynomial $U(z)$ has a positive coefficient at every degree between $0$ and $n-t$, because each factor $A_{c_i}(z)$ has positive coefficients in all degrees from $0$ to $c_i$. Since $n\ge r$, we may choose an integer $h$ satisfying
\[
  0\le h\le t-4
  \quad\text{and}\quad
  0\le r-4-h\le n-t.
\]
Indeed, the interval
\[
  \max\{0,r-4-(n-t)\}
  \le h\le
  \min\{t-4,r-4\}
\]
is non-empty. Therefore
\[
  C_2=[z^r]R_{2,t-4}(z)U(z)>0.
\]
Since $C_2>0$ and $H_{2,t}$ is non-linear on its domain, the convex function is not constant. A non-constant convex function cannot attain its maximum at an interior point. Hence one endpoint gives a strictly larger value.
\end{proof}

For $r=3$, the support statement in Lemma~\ref{lem:finite-pair-expansion} gives $[z^3]U(z)R_{j,t-2j}(z)=0$ for every $j\ge2$. Thus the preceding convex function is only affine, and the strictness argument does not apply. We handle triangles directly.

\begin{lem}\label{lem:three-balancing}
Let $n\ge3$ and $p\in(0,1)$. Among complete multipartite graphs on $n$ vertices, $T_2(n)$ uniquely maximises $\Phi_{3,p}$.
\end{lem}

\begin{proof}
Let $G=K_{n_1,\ldots,n_s}$, with $n_i\ge1$ for every $i$. Set
$A:=\sum_{i=1}^s\binom{n_i}{2}(n-n_i)$
and
$B:=\sum_{i=1}^s\binom{n_i}{3}$.
The quantity $A$ counts triples with two vertices in one part and the third vertex in another part. Such a triple is missing exactly one edge. The quantity $B$ counts triples contained in one part. Such a triple is missing three edges. Hence
$\Phi_{3,p}(G)=pA+p^3B$.
Rewrite this as
\[
  \Phi_{3,p}(G)=p(1-p^2)A+p^3(A+B).
\]

We first maximise $A$. Suppose that $s\ge3$, and let $x,y$ be the two smallest part sizes. Then
$x+y\le\frac{2n}{3}$.
Merge these two parts. The change in $A$ is
\[
\begin{aligned}
  &\binom{x+y}{2}(n-x-y)
  -\binom{x}{2}(n-x)
  -\binom{y}{2}(n-y)\\
  &\hspace{15mm}=\frac{xy}{2}\bigl(2n-3x-3y+2\bigr)>0.
\end{aligned}
\]
Thus a maximiser of $A$ has exactly two non-empty parts. If their sizes are $a$ and $n-a$, then
\[
  A=\frac{n-2}{2}a(n-a),
\]
which is uniquely maximised, up to interchanging the parts, when their sizes differ by at most one. Therefore $T_2(n)$ uniquely maximises $A$.

The quantity $A+B$ counts triples that are not copies of $K_3$ in $G$. Hence
\[
  A+B\le\binom n3,
\]
and equality holds for $T_2(n)$. Both coefficients $p(1-p^2)$ and $p^3$ are positive. Therefore $T_2(n)$ uniquely maximises $\Phi_{3,p}$.
\end{proof}

\begin{lem}\label{lem:min-parts}
Let $n\ge r\ge3$ and $p\in(0,1)$. If a complete $s$-partite graph on $n$ vertices maximises $\Phi_{r,p}$, then $s\ge r-1$.
\end{lem}

\begin{proof}
Suppose that $s\le r-2$. Since $n\ge r>s$, some part has at least two vertices. Split this part into two non-empty parts. For every $r$-set, the number of missing edges weakly decreases, because one class of previously missing pairs is turned into present pairs. After the split there are at most $s+1\le r-1$ parts. By the pigeonhole principle, every $r$-set still has at least one missing edge. Thus its local contribution remains of the form $p^j$ with $j\ge1$, and it weakly increases because $0<p<1$.

Choose one vertex from each of the two new parts and then choose any further $r-2$ distinct vertices. Such a choice is possible because $n\ge r$. For this $r$-set, at least the pair formed by the first two vertices changes from a missing edge to a present edge. Its number of missing edges strictly decreases and remains positive. Its contribution therefore strictly increases. This contradicts maximality.
\end{proof}

\begin{proof}[Proof of Theorem~\ref{thm:exact-turan}]
By Proposition~\ref{prop:complete-multipartite}, every extremal graph is complete multipartite.

If $r=3$, Lemma~\ref{lem:three-balancing} gives the stronger conclusion that the unique extremal graph is $T_2(n)$.

Suppose that $r\ge4$, and let the non-empty part sizes be $n_1,\ldots,n_s$. If two part sizes differ by at least two, choose such a pair and apply Lemma~\ref{lem:pair-balancing}. The original pair is neither merged nor balanced, so one of those two operations gives a strictly larger value. This contradicts extremality. Hence all non-empty part sizes differ by at most one, and the graph is $T_s(n)$.

Lemma~\ref{lem:min-parts} gives $s\ge r-1$. The value for $s=n$ is zero because $T_n(n)=K_n$ contains every $K_r$ already. The graph $T_{r-1}(n)$ has positive gain: choose two vertices from one part and one vertex from each of $r-2$ other parts. Thus $s\le n-1$. The bound $s\le S_r$ is proved in Lemma~\ref{lem:psi-bound} below. The exact maximisation formula follows.
\end{proof}

For later use, we record an exact formula for each candidate. Write
$n=qs+\ell, \quad 0\le\ell<s$.
Then $T_s(n)$ has $\ell$ parts of size $q+1$ and $s-\ell$ parts of size $q$. Lemma~\ref{lem:finite-generating} gives
\[
\begin{aligned}
  \Phi_{r,p}(T_s(n))=[z^r]\Big(&A_{q+1}(z)^\ell A_q(z)^{s-\ell}\\
  &-(1+(q+1)z)^\ell(1+qz)^{s-\ell}\Big).
\end{aligned}
\]

\subsection{The number of parts}\label{sec:clique-phases}

Let $Y_1,\ldots,Y_r$ be independent and uniform on $[s]$. Set
\[
  B_i:=|\{j:Y_j=i\}|,
  \qquad
  M_{r,s}:=\sum_{i=1}^s\binom{B_i}{2},
  \qquad
  \psi_{r,s}(p):=\E\bigl[p^{M_{r,s}}\ind_{\{M_{r,s}\ge1\}}\bigr].
\]

\begin{lem}\label{lem:psi-bound}
For every fixed $r\ge3$, there is a constant $S_r$ such that both of the following hold for every $p\in(0,1)$:
\begin{itemize}
\item if, for some $n\ge r$, $T_s(n)$ maximises $\Phi_{K_r,p}$ over all $n$-vertex graphs, then $s\le S_r$;
\item if $s$ maximises $\psi_{r,s}(p)$ over $s\ge r-1$, then $s\le S_r$.
\end{itemize}
\end{lem}

\begin{proof}
Each pair of balls has the same label with probability $1/s$, so $\E M_{r,s}=\binom r2/s$. Hence $\psi_{r,s}(p)\le p\PP(M_{r,s}\ge1)\le p\E M_{r,s}=p\binom r2/s$.
Set $b_r:=\PP(M_{r,r-1}=1)>0$. Since $\psi_{r,r-1}(p)\ge b_rp$, every maximising $s$ satisfies $s\le\binom r2/b_r$.

For the finite statement, let $n_1,\ldots,n_s$ be the part sizes of $T_s(n)$. A chosen $r$-set contributes at most $p$, and contributes zero unless it contains two vertices in one part. Thus
\[
\begin{aligned}
  \frac{\Phi_{r,p}(T_s(n))}{\binom nr}
  &\le p\binom r2
     \frac{\sum_{i=1}^s n_i(n_i-1)}{n(n-1)}
   \le \frac ps\binom r2.
\end{aligned}
\]
For the last inequality, write $n=qs+\ell$, where $0\le\ell<s$. Then
\[
  \frac{n(n-1)}s-\sum_{i=1}^s n_i(n_i-1)
  =\frac{qs(s-1)+\ell(\ell-1)}s\ge0.
\]

Let $d_r(n)$ be the proportion of $r$-sets in $T_{r-1}(n)$ that have two vertices in one part and one vertex in every other part. We have $d_r(n)>0$ for every $n\ge r$ and
\[
  \lim_{n\to\infty}d_r(n)
  =\binom r2\frac{(r-1)!}{(r-1)^r}>0.
\]
Consequently, $c_r:=\inf_{n\ge r}d_r(n)>0$, and $\Phi_{r,p}(T_{r-1}(n))/\binom nr\ge c_rp$. Every finite extremal candidate therefore satisfies $s\le\binom r2/c_r$. We may take $S_r=\binom r2\max\{b_r^{-1},c_r^{-1}\}$.
\end{proof}

For later use, fix $r$ and $s$, and let $n_1,\ldots,n_s$ be the part sizes of $T_s(n)$. For a vector $a=(a_1,\ldots,a_s)$ of non-negative integers, set $M(a):=\sum_i\binom{a_i}{2}$. Direct counting gives
\[
  \frac{\Phi_{r,p}(T_s(n))}{\binom nr}
  =\sum_{\substack{a_1+\cdots+a_s=r\\M(a)\ge1}}
    \frac{\prod_{i=1}^s\binom{n_i}{a_i}}{\binom nr}\,p^{M(a)}.
\]
Since $\lim_{n\to\infty}n_i/n=1/s$, each coefficient tends to $r!/(s^r\prod_i a_i!)$. Therefore, for every fixed $p\in(0,1)$,
\begin{equation}\label{eq:fixed-s-limit}
  \lim_{n\to\infty}
  \frac{\Phi_{r,p}(T_s(n))}{\binom nr}
  =\psi_{r,s}(p).
\end{equation}

\subsection{The two clique endpoints}

This subsection identifies the optimal number of parts near the two endpoints $p=0$ and $p=1$. Near zero, the leading coefficient counts configurations with exactly one colliding pair. Near one, the comparison is determined by the probability that at least one collision occurs.

The coefficient of $p$ in $\psi_{r,s}(p)$ is
\[
  \binom r2\frac{(s)_{r-1}}{s^r}.
\]
Indeed, $M_{r,s}=1$ exactly when one pair of balls shares a box and the other $r-2$ balls occupy distinct boxes different from that box. These are precisely the vertex sets inducing $K_r^-$ in the multipartite host, so the displayed coefficient is the limiting induced $K_r^-$-density of $T_s(n)$.

\begin{prop}\label{prop:clique-endpoints}
For every $r\ge3$, the sequence
\[
  \frac{(s)_{r-1}}{s^r},\qquad s\ge r-1,
\]
has a unique integer maximiser, denoted by $s_r^{(0)}$. There are constants $p_0(r),q_0(r)>0$ such that
\[
  \arg\max_{s\ge r-1}\psi_{r,s}(p)=\{s_r^{(0)}\}
  \quad\text{for }0<p<p_0(r),
\]
and
\[
  \arg\max_{s\ge r-1}\psi_{r,s}(p)=\{r-1\}
  \quad\text{for }1-q_0(r)<p<1.
\]
\end{prop}

\begin{proof}
Set
\[
  u_s:=\frac{(s)_{r-1}}{s^r}.
\]
For $s\ge r-1$,
\[
  \frac{u_{s+1}}{u_s}
  =\frac{s^r}{(s-r+2)(s+1)^{r-1}}=:R_s.
\]
For real $s>r-2$,
\[
  \frac{d}{ds}\log R_s
  =\frac{s-r(r-2)}{s(s+1)(s-r+2)}.
\]
Thus $R_s$ first decreases and then increases to $1$ from below. For $r\ge4$, $R_{r-1}>1$. Hence $u_s$ first increases and then decreases. For $r=3$, $u_s=(s-1)/s^2$ is uniquely maximised at $s=2$. Equality $R_s=1$ cannot hold for an integer $s$, because it would imply
\[
  (s+1)^{r-1}\mid s^r,
\]
contrary to $\gcd(s,s+1)=1$. This proves uniqueness.

The largest coefficient of $p$ is separated from all other such coefficients by a positive gap. The total contribution from events with $M_{r,s}\ge2$ is at most $p^2$. Lemma~\ref{lem:psi-bound} reduces the comparison to finitely many $s$. Therefore $s_r^{(0)}$ is uniquely optimal for all sufficiently small $p$.

At $p=1$,
\[
  \psi_{r,r-1}(1)=1,
\]
whereas, for every $s\ge r$,
\[
  \psi_{r,s}(1)
  =1-\frac{(s)_r}{s^r}<1.
\]
Again only finitely many $s$ need be considered. Continuity proves the last assertion.
\end{proof}

For $r\ge4$, the inducibility theorem of Liu, Mubayi, and Reiher \cite[Theorem~1.13]{LiuMubayiReiher} gives the explicit value
\[
  s_r^{(0)}=\left\lceil\frac{(r-2)(3r+1)}6\right\rceil,
  \qquad
  i(K_r^-)=\binom r2\frac{(s_r^{(0)})_{r-1}}{(s_r^{(0)})^r}.
\]
Proposition~\ref{prop:clique-endpoints} shows that this induced extremal template remains optimal for random completion throughout a non-zero interval of probabilities. In particular, $s_4^{(0)}=5$, whereas the large-probability endpoint has three parts.

\section{Concluding remarks}

The results describe the same extremal quantity in three regimes. If $\lim_{n\to\infty}p(n)=0$, the leading term counts potential copies of $F$ that are missing one edge; for cliques, this is exactly the inducibility problem for $K_r^-$. For fixed $p\in(0,1)$, the problem is a graphon variational problem. Dominating bipartite graphs have regular or quasirandom extremisers of an explicit density. For $\lim_{n\to\infty}p(n)=1$, the extremisers are within $o(n^2)$ edge edits of an $F$-free graph and have $\ex(n,F)+o(n^2)$ edges.

The fixed-probability result suggests the following extension.

\begin{conjecture}\label{conj:trees}
Let $T$ be a tree with $m\ge2$ edges and let $p\in(0,1)$. Then
\[
  \gamma_T(p)=\Lambda_m(p),
\]
and the extremal graphons are exactly the $\rho_m(p)$-regular graphons.
\end{conjecture}

The conjecture holds for stars and for paths of even length. Paths of odd length, beginning with $P_4$, are not dominating, so a different inequality is needed.

For cliques, Theorem~\ref{thm:exact-turan} reduces the finite problem to the family $T_s(n)$. The small-probability template is inherited from the inducibility of $K_r^-$, while the large-probability template is the Tur\'an graph $T_{r-1}(n)$. The $K_4$ calculation suggests that the interpolation between these two extremal problems follows a monotone sequence of phase transitions.

\begin{conjecture}\label{conj:staircase}
Fix $r\ge3$, and set $a:=r-1$ and $b:=s_r^{(0)}$. There are transition probabilities $(\tau_s)_{s=a}^{b+1}$ satisfying
\[
  \tau_{b+1}=0,\qquad \tau_a=1,\qquad
  \tau_{s+1}<\tau_s\quad(a\le s\le b)
\]
such that, for every integer $s$ with $a\le s\le b$,
\[
  \arg\max_{j\ge r-1}\psi_{r,j}(p)=\{s\}
  \quad\text{whenever }\tau_{s+1}<p<\tau_s.
\]
At each interior transition $\tau_s$, where $a+1\le s\le b$, the maximising set is exactly $\{s,s-1\}$.

If $a=b$, the statement means that $a$ is the unique maximiser throughout $(0,1)$ and there are no interior transitions.
\end{conjecture}

Theorem~\ref{thm:exact-turan} bounds the optimal number of parts in terms of $r$. We leave the following quantitative questions for further study.

\begin{problem}\label{prob:optimal-parts}
For fixed $r$, find sharp bounds, uniform for $p\in(0,1)$, on
\[
 \left|\frac{\CG_{K_r,p}(n)}{\binom nr}-\max_{s\ge r-1}\psi_{r,s}(p)\right|.
\]

For fixed $p\in(0,1)$, choose $s_r(p)$ maximising $\psi_{r,s}(p)$ over $s\ge r-1$. Find an asymptotic formula for $s_r(p)$ and determine $\lim_{r\to\infty}\max_{s\ge r-1}\psi_{r,s}(p)$.
\end{problem}

A broader problem is to characterise the graphs $F$ for which the constant graphon is extremal at every fixed completion probability. Theorem~\ref{thm:dominating} gives a general sufficient condition, but domination is not known to be necessary.

\section*{Acknowledgements}

The authors thank D\'aniel Gerbner for helpful discussions and useful suggestions.

\section*{Declaration of AI use}

ChatGPT 5.6 was used to assist with calculations and preliminary preparation of this work. The authors take full responsibility for the correctness of all proofs in this paper.

\appendix
\section{The calculation for four-cliques}\label{app:K4}

For complete multipartite hosts, the calculation has a direct interpretation in terms of induced subgraphs. Let $E_4$ denote the edgeless graph on four vertices. The only incomplete induced graphs on four vertices in such a host are $K_4^-$, $C_4$, $K_{1,3}$, and $E_4$. Hence \eqref{eq:induced-clique-gain} becomes
\[
\begin{aligned}
  \Phi_{K_4,p}(G)
  ={}&pN_{\mathrm{ind}}(K_4^-,G)
      +p^2N_{\mathrm{ind}}(C_4,G)\\
     &+p^3N_{\mathrm{ind}}(K_{1,3},G)
      +p^6N_{\mathrm{ind}}(E_4,G).
\end{aligned}
\]
The next lemma evaluates these four weighted induced counts for $T_s(n)$ in the limit. The phase transitions occur when the gain from the higher-order terms outweighs the loss in induced $K_4^-$-density.

\begin{lem}\label{lem:psi4}
For every integer $s\ge1$,
\[
  \psi_{4,s}(p)
  =\frac{
      6(s-1)(s-2)p
      +3(s-1)p^2
      +4(s-1)p^3
      +p^6
    }{s^3}.
\]
\end{lem}

\begin{proof}
The non-trivial occupancy types of four labelled balls are $2+1+1$, $2+2$, $3+1$, and $4$. Their assignment counts and collision numbers are
\[
\begin{array}{c|c|c}
\text{type}&\text{number of assignments}&M\\
\hline
2+1+1&6s(s-1)(s-2)&1\\
2+2&3s(s-1)&2\\
3+1&4s(s-1)&3\\
4&s&6.
\end{array}
\]
For type $2+1+1$, choose the repeated pair in six ways, its box in $s$ ways, and the ordered distinct boxes of the remaining two labelled balls in $(s-1)(s-2)$ ways. The other counts follow similarly. Divide by $s^4$ and multiply each type by $p^M$.
\end{proof}

\begin{lem}\label{lem:K4-large-s}
For every integer $s\ge6$ and every $p\in(0,1)$,
\[
  \psi_{4,5}(p)>\psi_{4,s}(p).
\]
\end{lem}

\begin{proof}
Lemma~\ref{lem:psi4} gives
\[
  \psi_{4,5}(p)-\psi_{4,s}(p)
  =\frac{p(s-5)}{125s^3}B_s(p),
\]
where
\[
\begin{aligned}
  B_s(p)={}&(s^2+5s+25)p^5
  +(16s^2+80s-100)p^2\\
  &+(12s^2+60s-75)p
  +(72s^2-390s+300).
\end{aligned}
\]
The coefficient of $p^5$ is positive. At $s=6$, the other three coefficients are $956$, $717$, and $552$. Their derivatives with respect to $s$ are
\[
  32s+80,
  \qquad
  24s+60,
  \qquad
  144s-390,
\]
which are positive for $s\ge6$. Hence every displayed coefficient is positive.
\end{proof}

\begin{lem}\label{lem:K4-difference}
For $p\in(0,1)$,
\[
  \psi_{4,5}(p)-\psi_{4,4}(p)
  =-\frac p{8000}
  \left(61p^5+476p^2+357p-108\right)
\]
and
\[
  \psi_{4,4}(p)-\psi_{4,3}(p)
  =-\frac p{1728}
  \left(37p^5+188p^2+141p-204\right).
\]
Each bracketed polynomial has exactly one root in $(0,1)$. The first root lies in $(1/5,1/4)$ and the second lies in $(2/3,3/4)$.
\end{lem}

\begin{proof}
The two identities follow by substituting $s=3,4,5$ in Lemma~\ref{lem:psi4} and collecting powers of $p$.

Let
\[
  P_{54}(p):=61p^5+476p^2+357p-108.
\]
Then
\[
  P_{54}'(p)=305p^4+952p+357>0
\]
on $(0,1)$, while
\[
  P_{54}(1/5)<0<P_{54}(1/4).
\]
Thus $P_{54}$ has a unique root $\alpha_4\in(1/5,1/4)$.

Similarly, for
\[
  P_{43}(p):=37p^5+188p^2+141p-204,
\]
one has
\[
  P_{43}'(p)=185p^4+376p+141>0
\]
and
\[
  P_{43}(2/3)<0<P_{43}(3/4).
\]
Thus $P_{43}$ has a unique root $\beta_4\in(2/3,3/4)$. In particular, $\alpha_4<\beta_4$.
\end{proof}

\begin{proof}[Proof of Theorem~\ref{thm:K4}]
Lemma~\ref{lem:K4-large-s} excludes $s\ge6$. To exclude $s=1,2$ at the level of limiting template values, Lemma~\ref{lem:psi4} gives
\[
  \psi_{4,3}(p)-\psi_{4,2}(p)
  =\frac p{216}(96-33p-44p^2-19p^5)>0
\]
and
\[
  \psi_{4,2}(p)-\psi_{4,1}(p)
  =\frac{p^2}{8}(3+4p-7p^4)>0.
\]
The first bracket is positive because the quantities being subtracted have total less than $33+44+19=96$. The second is positive because $7p^4<7p<3+4p$ for $0<p<1$. It remains to compare $s=3,4,5$.

For $0<p<\alpha_4$, Lemma~\ref{lem:K4-difference} gives
\[
  \psi_{4,5}(p)>\psi_{4,4}(p)>\psi_{4,3}(p).
\]
At $p=\alpha_4$, the first two values are equal and exceed the third. For $\alpha_4<p<\beta_4$, the value for $s=4$ exceeds those for $s=3,5$. At $p=\beta_4$, the values for $s=3,4$ are equal and exceed the value for $s=5$. Finally, for $\beta_4<p<1$,
\[
  \psi_{4,3}(p)>\psi_{4,4}(p)>\psi_{4,5}(p).
\]
The numerical values are obtained by evaluating the two roots. By Lemma~\ref{lem:psi-bound}, only finitely many part numbers need be considered. Applying \eqref{eq:fixed-s-limit} to each of them gives the asymptotic graph statement. For each fixed $p\notin\{\alpha_4,\beta_4\}$, the finitely many candidate limiting values have a positive gap. Hence \eqref{eq:fixed-s-limit} and Theorem~\ref{thm:exact-turan} give an integer $N(p)$ such that, for all $n\ge N(p)$, the unique extremal graph is the corresponding $T_s(n)$, up to isomorphism.
\end{proof}

\end{document}